\documentclass[11pt]{extarticle}

\usepackage{amsmath}
\usepackage{amsthm}

\usepackage{silence}
\usepackage{aliascnt}
\usepackage{amssymb}
\usepackage{latexsym}
\usepackage{amsfonts,setspace}
\usepackage{fullpage}
\usepackage{blkarray}
\usepackage{indentfirst}
\usepackage{algorithmic}
\usepackage{algorithm}
\usepackage{color}
\usepackage{changepage}
\usepackage{paralist}
\usepackage{mathtools}
\usepackage{mathabx,epsfig}
\usepackage{tikz}
\usepackage{bm}
\usepackage{verbatim}
\DeclareUnicodeCharacter{2203}{\ensuremath{\exists}}
\DeclareUnicodeCharacter{2192}{\ensuremath{\to}}
\DeclareUnicodeCharacter{2227}{\ensuremath{\land}}
\DeclareUnicodeCharacter{2200}{\ensuremath{\forall}}
\let\oldtextit\textit 
\renewcommand\emph[1]{\oldtextit{\color{RoyalBlue}#1}}
\definecolor{RoyalBlue}{cmyk}{1, 0.50, 0, 0}
\usepackage{todonotes}

\usepackage{makecell}
\usepackage{pict2e}
\usepackage{hyperref}
\usepackage{cleveref}
\Crefname{thm}{Theorem}{Theorems}
\Crefname{cor}{Corollary}{Corollaries}
\crefname{prop}{proposition}{propositions}
    \crefname{lem}{lemma}{Lemmas}

    \theoremstyle{definition}
    \newtheorem{defi}{Definition}
    
\newtheorem{claim}{Claim}
\newtheorem{thm}{Theorem}    
    \newaliascnt{lem}{thm}
    \newtheorem{lem}[lem]{Lemma}
    \aliascntresetthe{lem}
    
    \newaliascnt{rmk}{thm}
    \newtheorem{rmk}[rmk]{Remark}
    \aliascntresetthe{rmk}
    
    \newaliascnt{prop}{thm}
    
    \aliascntresetthe{prop}
    
    \newaliascnt{conj}{thm}
    
    \aliascntresetthe{conj}
    \newaliascnt{example}{thm}
    \newtheorem{example}[example]{Example}
    \aliascntresetthe{example}
    
    \newaliascnt{cor}{thm}
    \newtheorem{cor}[cor]{Corollary}
    \aliascntresetthe{cor}

\newcommand{\mainfilecheck}[1]{0}

\normalbaselines

\newcommand{\x}{x}

\title{A posteriori certification of homotopy paths}
\makeatletter
\def\thanks#1{\protected@xdef\@thanks{\@thanks
        \protect\footnotetext{#1}}}
\makeatother
\author{Kisun Lee\thanks{\hspace*{-1.8em}Department of Mathematical Sciences, Korea Advanced Institute of Science \& Technology (KAIST)\\
\texttt{email:} \href{mailto:kisunl@kaist.ac.kr}{kisunl@kaist.ac.kr}, \texttt{URL:} \href{https://klee669.github.io}{https://klee669.github.io}}}
\date{}

\begin{document}

\maketitle

\begin{abstract}
We present an a posteriori algorithm for certifying solution paths of homotopies and its implementation in the Julia package \texttt{CertifiedHomotopyTracking.jl}. From the approximate roots generated by a numerical tracker, we construct a chain of tubes and prove that it contains a unique regular solution path. To improve certification efficiency, we adaptively merge consecutive numerical steps into longer intervals and combine polynomial preconditioning with a multivariate Rouch\'e test. In our experiments, this approach certifies longer intervals and uses fewer tubes than existing interval-based certified homotopy tracking. We prove that the number of certification attempts grows at most linearly with the final tube count, regardless of how many steps the tracker takes. Because its certificates can be verified without the original tracking data, the package could serve as an independent certifier in computer-assisted proofs.
\end{abstract}

\section{Introduction}

Given a numerical approximation to a root of a polynomial system, we can often prove that a specified neighborhood of the approximation contains exactly one root. When a solver returns several approximations, we can also certify that they correspond to distinct roots. Such a posteriori certification methods based on Smale's $\alpha$-theory \cite[Chapter 8]{BlumCuckerShubSmale1998} and interval arithmetic \cite{MooreKearfottCloud2009} provide such guarantees independently of the numerical solver \cite{BreidingRoseTimme2023,BurrLeeLeykin2019,HauensteinSottile2012,Lee2019M2}.

In homotopy continuation, however, a posteriori root certification alone cannot establish which starting root continues to which target root. A numerical tracker can switch from one path to another and still converge to a root of the target system. Such \emph{path jumping} can change the permutation computed along a loop. The correctness of these permutations is essential for monodromy and braid computations \cite{DuffLee2026Graphs,GuillemotLairez2026Braids,GuillemotVoight2026}. These applications have motivated developing \emph{certified homotopy tracking}.

Certified trackers differ in how they rule out path jumping at each step. One approach is to enclose successive segments of the path. \cite{KearfottXing1994} used an interval Newton test to construct a sequence of boxes along a curve. To follow the curve's local direction more closely, \cite{MartinEtAl2013} later replaced the boxes with parallelotopes. A second approach is to control the convergence of Newton's method. \cite{BeltranLeykin2012,BeltranLeykin2013} used Smale's $\alpha$-theory to choose step sizes that keep the iterates in the basin of the intended root. For Newton homotopies, \cite{HauensteinLiddell2016} showed how to incorporate an Euler predictor into this approach. For univariate polynomials, \cite{XuBurrYap2018} relaxed the convergence requirement by using subdivision and root counting to maintain well-isolated approximations. Recent interval methods \cite{DuffLee2024,guillemot2025certified,GuillemotLairez2024,Lee2025Krawczyk} based on the Krawczyk operator \cite{Krawczyk1969} have made certified path tracking practical for various problems.

One drawback of a ``direct'' certified tracker is that it may have to take much shorter steps than numerical accuracy alone requires. A natural alternative is to compute the path numerically and certify it a posteriori. In 1984, B\"ohmer, Hemker and Stetter \cite[p. 9]{BohmerHemkerStetter1984} observed that \textit{``the evaluation of interval mappings is computationally expensive''} and proposed to \textit{``generate a good approximation $\tilde{z}$ for $z^*$ in a conventional way''} before testing an inclusion around it. \cite{HauensteinHaywoodLiddell2014} developed an a posteriori algorithm for Newton homotopies and implemented it in \texttt{Cadenza}. The method uses $\alpha$-theory to certify individual steps independently. More generally, \cite[Section 6.4]{vanDerHoeven2015} advocated completing the numerical computation first and using the resulting data to certify path segments in parallel.

A posteriori path certification also offers several practical advantages. As noted in \cite{HauensteinHaywoodLiddell2014}, we can defer expensive certification until the end of a numerical computation. This allows us to explore many paths at relatively low cost, use preliminary results to guide the search, and certify only the paths needed for the final argument. Also, modern numerical trackers are often robust enough to provide accurate approximations of a proposed path segment. Since these approximations are available before certification begins, we can certify different segments of the same path in parallel.

We present an a posteriori algorithm for certifying solution paths of homotopies and its implementation in the Julia package \texttt{CertifiedHomotopyTracking.jl} (CHT).\footnote{\url{https://github.com/klee669/CertifiedHomotopyTracking.jl}} From the approximations recorded by a numerical tracker, CHT constructs a chain of tubes. We use a multivariate Rouch\'e test to certify a unique regular solution path in each tube and verify that these paths agree at the shared endpoints. \cite[Sections 6.3 and 7.1]{vanDerHoeven2015} developed tubular Taylor models for path tracking and used Rouch\'e's theorem for univariate root clusters. \cite[Section 6.1]{Guillemot2026} proposed a multivariate Rouch\'e criterion for tracking. To our knowledge, CHT is the only available implementation for a posteriori certification of homotopy paths.

A key ingredient in certifying long and thin tubes is polynomial preconditioning. Numerical trackers use the Jacobian at each step for path predictions and Newton corrections. Over a long interval, this Jacobian may vary. CHT captures this variation by approximating the inverse Jacobian with a polynomial matrix. Experiments in \Cref{sec:preconditioning_experiments} show that this strategy certifies longer intervals and covers the same paths with substantially fewer tubes.

Once tracking is complete, the numerical steps need not dictate where one tube ends and the next begins. We exploit this freedom by developing an adaptive algorithm that seeks to cover several consecutive steps with a single tube (\Cref{sec:coarsening_subdivision,sec:coarsening_experiments}).

Our complexity analysis bounds the cost of this search in terms of the size of the resulting certificate. In \Cref{sec:coarsening_cost}, we prove that the total number of certification attempts, including unsuccessful attempts, grows at most linearly with the final tube count. The bound has no explicit dependence on the number of numerical steps.

We envision CHT as an independent certification module for computer-assisted proofs. CHT turns the output of a numerical tracker into a chain of tube certificates that a separate verifier can check given the homotopy and the starting point. In \Cref{sec:outlook}, we illustrate this approach by proving a continuation result in Lean from two tubes computed by CHT.

The rest of the paper is organized as follows. In \Cref{sec:tube}, we introduce tube certificates and show how to verify them using Bernstein coefficients. \Cref{sec:posteriori} describes how to construct a chain of tube certificates from the output of a numerical tracker. We present the implementation in \Cref{sec:implementation} and report numerical experiments in \Cref{sec:experiments}. In \Cref{sec:complexity}, we bound the number of certification attempts and give sufficient conditions for successful certification. We conclude with future directions.

\section{Tube certificates}\label{sec:tube}
Let $f=\begin{bmatrix}
    f_1&\cdots &f_n
\end{bmatrix}^\top:\mathbb{C}^n\to\mathbb{C}^n$ be an analytic system and $c\in\mathbb{C}^n$ be an approximation of a root $c^\star\in\mathbb{C}^n$ of $f$, i.e., $f(c^\star)=\boldsymbol{0}$. We want to certify that there is exactly one root near $c$. We recall \emph{Rouch\'e's theorem}. Let $\Omega\subset\mathbb{C}$ be a bounded domain with a simple closed boundary $\partial\Omega$, and let $g$ and $h$ be holomorphic in a neighborhood of $\overline{\Omega}$. If $|g(z)-h(z)|<|h(z)|$ for all $z\in\partial\Omega$, then $g$ and $h$ have the same number of roots in $\Omega$, counted with multiplicity.

For $n=1$, we take $g(w)=Af(c+w)$ with $A\neq0$ and $h(w)=w$, the identity function, which has exactly one simple root at $w=0$. We consider the open disk $\Omega=\{w\in\mathbb{C}\mid |w|<r\}$ centered at the origin.

For a multivariate system, we consider a nonsingular matrix $A\in\mathbb{C}^{n\times n}$, a vector of positive radii $r=\begin{bmatrix}r_1&\cdots&r_n\end{bmatrix}^\top\in\mathbb{R}^n_{>0}$, and a polydisc $P_r=\{w\in\mathbb{C}^n\mid |w_i|\leq r_i,\ i=1,\dots,n\}$. If $|(Af(c+w))_i-w_i|<r_i$ for each $i=1,\dots,n$ and every $w\in P_r$ with $|w_i|=r_i$, then $f$ has exactly one simple root in $(c+P_r)^\circ$. Indeed, the maximum modulus principle in each variable $w_i$ extends the corresponding inequality to all of $P_r$. The multivariate Rouch\'e theorem \cite[Theorem 2.1]{VerscheldeHaegemans1994} then applies with the norm $\max_i \frac{|w_i|}{r_i}$. \cite[Section 6.1, equation (6.2)]{Guillemot2026} uses the same comparison with the identity map in the order-$0$ criterion for root isolation.

The Taylor expansion gives $Af(c+w)-w=\sum_\beta a_\beta w^\beta$ where $a_\beta=\begin{bmatrix}a_{1,\beta}&\cdots&a_{n,\beta}\end{bmatrix}^\top$. Since $|w^\beta|\leq r^\beta$ whenever $w\in P_r$ where $r^\beta=\prod_{j=1}^n r_j^{\beta_j}$, we have \[|(Af(c+w))_i-w_i|\leq\sum_\beta |a_{i,\beta}|r^\beta.\] Hence, $\sum_\beta |a_{i,\beta}|r^\beta<r_i$ for each $i=1,\dots,n$ suffices to certify a root. Thus, root certification reduces to checking inequalities involving the Taylor coefficients.

We consider a homotopy $(f_t)_{t\in[0,1]}$ of analytic systems such that $(x,t)\mapsto f_t(x)$ is analytic in a neighborhood of $\mathbb{C}^n\times[0,1]$. A \emph{solution path} is a continuous map $t\mapsto c^\star(t)$ from $[0,1]$ to $\mathbb{C}^n$ satisfying $f_t(c^\star(t))=\boldsymbol{0}$ for all $t\in[0,1]$. It is \emph{regular} if $Df_t(c^\star(t))$ is nonsingular for all $t\in[0,1]$. Let $p:[0,1]\to\mathbb{C}^n$ be an analytic approximation of $c^\star(t)$ and $A:[0,1]\to\mathbb{C}^{n\times n}$ be an analytic matrix-valued function. We similarly expand \[A(t)f_t(p(t)+w)-w=\sum_\beta a_\beta(t)w^\beta.\] The coefficients $a_\beta(t)$ are analytic in $t$. Let $I\subset[0,1]$ be a closed interval. If $\sum_\beta\sup_{t\in I}|a_{i,\beta}(t)|r^\beta<r_i$ for each $i=1,\dots,n$, then the multivariate Rouch\'e theorem guarantees that $A(t)f_t(p(t)+w)$ has exactly one simple root $w^\star(t)$ in $P_r^\circ$ for all $t\in I$. Since $A(t)Df_t(p(t)+w^\star(t))$ is nonsingular, so is $A(t)$. Hence, $f_t$ has exactly one simple root in $(p(t)+P_r)^\circ$. By the implicit function theorem and uniqueness, these roots form a regular solution path over $I$.

\subsection{A multivariate Rouch\'e test}\label{sec:tube_certificate}

Let $I=[a,a+h]\subset[0,1]$ with $h>0$. We parametrize $I$ by $t=a+hv$ with $v\in[0,1]$. Let $p:[0,1]\to\mathbb{C}^n$ be an analytic map and $r\in\mathbb{R}_{>0}^n$. We call the family of polydiscs $\mathcal{T}(v)=p(v)+P_r$ for $v\in[0,1]$ a \emph{tube} over $I$ with \emph{centerline} $p$ and radii $r$. For a related approach to path certification using tubular Taylor models, see \cite[Section 6.3]{vanDerHoeven2015}.

Let $A:[0,1]\to\mathbb{C}^{n\times n}$ be an analytic matrix-valued function. As before, we expand
\begin{equation}\label{eq:tube_expansion}
    A(v)f_{a+hv}(p(v)+w)-w=\sum_\beta a_\beta(v)w^\beta.
\end{equation}
We define the \emph{certification score} of $(I,p,A,r)$ by
\begin{equation}\label{eq:certification_score}
    q(I,p,A,r)=\max_{1\leq i\leq n}\frac{1}{r_i}\sum_\beta\sup_{v\in[0,1]}|a_{i,\beta}(v)|r^\beta.
\end{equation}
The sums converge by the Cauchy estimates applied uniformly in $v$ on the larger polydisc $P_{2r}$. Dividing each bound by $r_i$ gives a relative certification margin of at least $1-\rho$ in every coordinate whenever $q\leq\rho<1$, a condition we use in the complexity analysis.

\begin{defi}\label{def:tube_certificate}
    We call $(I,p,A,r)$ a \emph{tube certificate} for the homotopy $(f_t)_{t\in[0,1]}$ if $q(I,p,A,r)<1$.
\end{defi}

By the preceding discussion, a tube certificate guarantees a unique regular solution path $c^\star(t)$ on $I$ satisfying $c^\star(a+hv)\in \mathcal{T}(v)$ for all $v\in[0,1]$.

Let $0=t_0<\cdots<t_B=1$. Suppose that we have a tube certificate for each interval $I_j=[t_{j-1},t_j]$ and denote the corresponding tube by $\mathcal{T}_j$. To certify a single solution path over $[0,1]$, we need to verify that the paths on adjacent intervals agree at their common endpoint $t_j$. The polydiscs $\mathcal{T}_j(1)$ and $\mathcal{T}_{j+1}(0)$ may intersect even when they contain distinct roots of $f_{t_j}$.

For each $j=1,\dots,B-1$, suppose that we have certified a root of $f_{t_j}$ in a polydisc $c_j+P_{s_j}$ satisfying
\[c_j+P_{s_j}\subset \mathcal{T}_j(1)\cap \mathcal{T}_{j+1}(0).\]
Since $\mathcal{T}_j(1)$ and $\mathcal{T}_{j+1}(0)$ each contain exactly one root of $f_{t_j}$, both paths pass through the certified root at $t_j$. Thus, the paths form a regular solution path over $[0,1]$. If $\mathcal{T}_1(0)$ contains the start root, the connected tube certificates certify its continuation to $t=1$.

\subsection{Verification via Bernstein coefficients}\label{sec:bernstein}

For the remainder of this paper, we assume that $f_t$ is polynomial in both $x$ and $t$ and that $p$ and $A$ are polynomial in $v$. Under these assumptions, the Taylor expansion is finite and each $a_{i,\beta}(v)$ is a univariate polynomial in $v$. We use the \emph{Bernstein basis} to reduce the overestimation from repeated use of interval arithmetic.

To bound the suprema in \eqref{eq:certification_score}, we write each nonzero coefficient $a_{i,\beta}(v)$ of degree $m$ in the Bernstein basis as
\[a_{i,\beta}(v)=\sum_{k=0}^m b_{i,\beta,k}\binom{m}{k}v^k(1-v)^{m-k}.\]
We call $b_{i,\beta,0},\dots,b_{i,\beta,m}$ the \emph{Bernstein coefficients} of $a_{i,\beta}(v)$. Since the Bernstein basis polynomials are nonnegative on $[0,1]$ and sum to one, each $a_{i,\beta}(v)$ is a convex combination of its Bernstein coefficients in $\mathbb{C}$. The Bernstein range enclosure property \cite{TitiGarloff2019} thus gives
\[\sup_{v\in[0,1]}|a_{i,\beta}(v)|\leq\max_{0\leq k\leq m}|b_{i,\beta,k}|,\]
and we obtain
\[q(I,p,A,r)\leq q_{\mathrm{B}}(I,p,A,r):=\max_{1\leq i\leq n}\frac{1}{r_i}\sum_\beta\left(\max_k |b_{i,\beta,k}|\right)r^\beta.\]
Thus, the condition $q_{\mathrm{B}}(I,p,A,r)<1$, which we call the \emph{Bernstein test}, suffices to verify a tube certificate.

For fixed $I,p$ and $A$, we can reuse the Bernstein coefficients as we vary $r$.

\begin{rmk} \begin{enumerate}
    \item With $I,p,A$ and $r$ fixed, we may sharpen the bound on each $|a_{i,\beta}(v)|$ by bisecting the range $[0,1]$ of the local parameter $v$ and taking the larger of the two Bernstein bounds \cite[Section 5]{TitiGarloff2019}. This can certify a single tube over $I$ even when $q_{\mathrm{B}}(I,p,A,r)\geq1$ on the full interval. Our implementation uses a single Bernstein bound for each coefficient over the full interval $v\in[0,1]$.
    \item Under the same coefficient-wise bounds, the Rouch\'e test may be sharper than the mean-value form Krawczyk test \cite{BurrLeeLeykin2019,Krawczyk1969}. Both tests use the same bound for the constant term in \eqref{eq:tube_expansion}. For fixed $v$, consider a nonconstant term $a_{i,\beta}(v)w^\beta$. The Rouch\'e test bounds its modulus directly by $|a_{i,\beta}(v)|r^\beta$ on $P_r$. The Krawczyk test bounds the Jacobian and the displacement separately, giving
    \[\sum_{j=1}^n r_j\sup_{w\in P_r}\left|\frac{\partial}{\partial w_j}\left(a_{i,\beta}(v)w^\beta\right)\right|=\sum_{j=1}^n\beta_j|a_{i,\beta}(v)|r^\beta=|\beta|\,|a_{i,\beta}(v)|r^\beta.\]
    Thus, the Rouch\'e test saves a factor of $|\beta|$ for each nonlinear term.
\end{enumerate}
\end{rmk}

\section{A posteriori certification}\label{sec:posteriori}

A numerical tracker chooses its steps to approximate a solution path. Once tracking is complete, we can use the approximations at both ends of a proposed interval to construct a tube certificate. In particular, a single tube may cover several numerical steps, while a single numerical step may require several tubes.

Let $0=\tau_0<\cdots<\tau_N=1$. We call the sequence $(\tau_i,\tilde{c}_i)_{i=0}^N$ a \emph{numerical trace} where $\tilde{c}_i\in\mathbb{C}^n$ approximates a root of $f_{\tau_i}$. For the discussion below, we assume that whenever we use a node at time $t$ as an endpoint, we have refined the approximation to $c_t$ and certified that $c_t+P_{s_t}$ contains exactly one simple root of $f_t$. We do not assume that the roots at different nodes lie on the same solution path. Given a starting root of $f_0$, our aim is to certify its continuation to $t=1$ by constructing a sequence of connected tube certificates as in \Cref{sec:tube_certificate}.

\begin{figure}[htbp]
\centering
\begin{tikzpicture}[font=\small,>=stealth,y=0.78cm,
    stepbox/.style={draw,line width=0.5pt,rounded corners=2pt,minimum width=5.8cm,minimum height=0.60cm,inner ysep=2pt,align=center},
    sidebox/.style={stepbox,minimum width=3.35cm,minimum height=0.96cm},
    terminal/.style={draw,line width=0.55pt,rounded corners=9pt,minimum width=4.7cm,minimum height=0.64cm,inner ysep=2pt},
    decision/.style={draw,line width=0.55pt},
    flow/.style={->,line width=0.7pt},
    branch/.style={->,line width=0.5pt,rounded corners=4pt},
    answer/.style={font=\footnotesize,inner sep=2pt}]
\node[terminal,line width=1pt] (start) at (0,0) {\textbf{Start} with $i=0$ and $h=h_0$};
\node[stepbox] (choose) at (0,-1.16) {Select $[\tau_i,\tau_j]$ from the trace};
\node[stepbox] (trial) at (0,-2.32) {Apply \textsc{CertifySegment}};
\draw[decision] (0,-3.13) -- (1.7,-3.73) -- (0,-4.33) -- (-1.7,-3.73) -- cycle;
\node at (0,-3.73) {Certified?};
\node[sidebox] (retry) at (-5.68,-3.73) {Choose an earlier\\right endpoint};
\node[sidebox] (split) at (5.68,-3.73) {Bisect and certify\\recursively};
\node[stepbox] (advance) at (0,-5.25) {Append to the chain and set $i=j$};
\draw[decision] (0,-6.06) -- (1.7,-6.66) -- (0,-7.26) -- (-1.7,-6.66) -- cycle;
\node at (0,-6.66) {At $t=1$?};
\node[terminal] (done) at (0,-8.19) {Return the chain of tubes};
\draw[flow] (start) -- (choose);
\draw[flow] (choose) -- (trial);
\draw[flow] (trial) -- (0,-3.13);
\draw[flow] (0,-4.33) -- node[answer,right] {Yes} (advance);
\draw[flow] (advance) -- (0,-6.06);
\draw[flow] (0,-7.26) -- node[answer,right] {Yes} (done);
\draw[branch] (-1.7,-3.73) -- node[answer,above] {No, $j>i+1$} (retry.east);
\draw[branch] (retry.north) |- (trial.west);
\draw[branch] (1.7,-3.73) -- node[answer,above] {No, $j=i+1$} (split.west);
\draw[branch] (split.south) |- node[answer,pos=0.75,above] {Success} (advance.east);
\draw[branch] (-1.7,-6.66) -- node[answer,near start,above] {No} (-8.05,-6.66) |- (choose.west);
\path (8.05,0);
\end{tikzpicture}
\caption{Control flow of \textsc{CertifyTrace}. Failure to certify a required root or to complete recursive subdivision terminates the procedure with failure.}
\label{fig:certification_overview}
\end{figure}
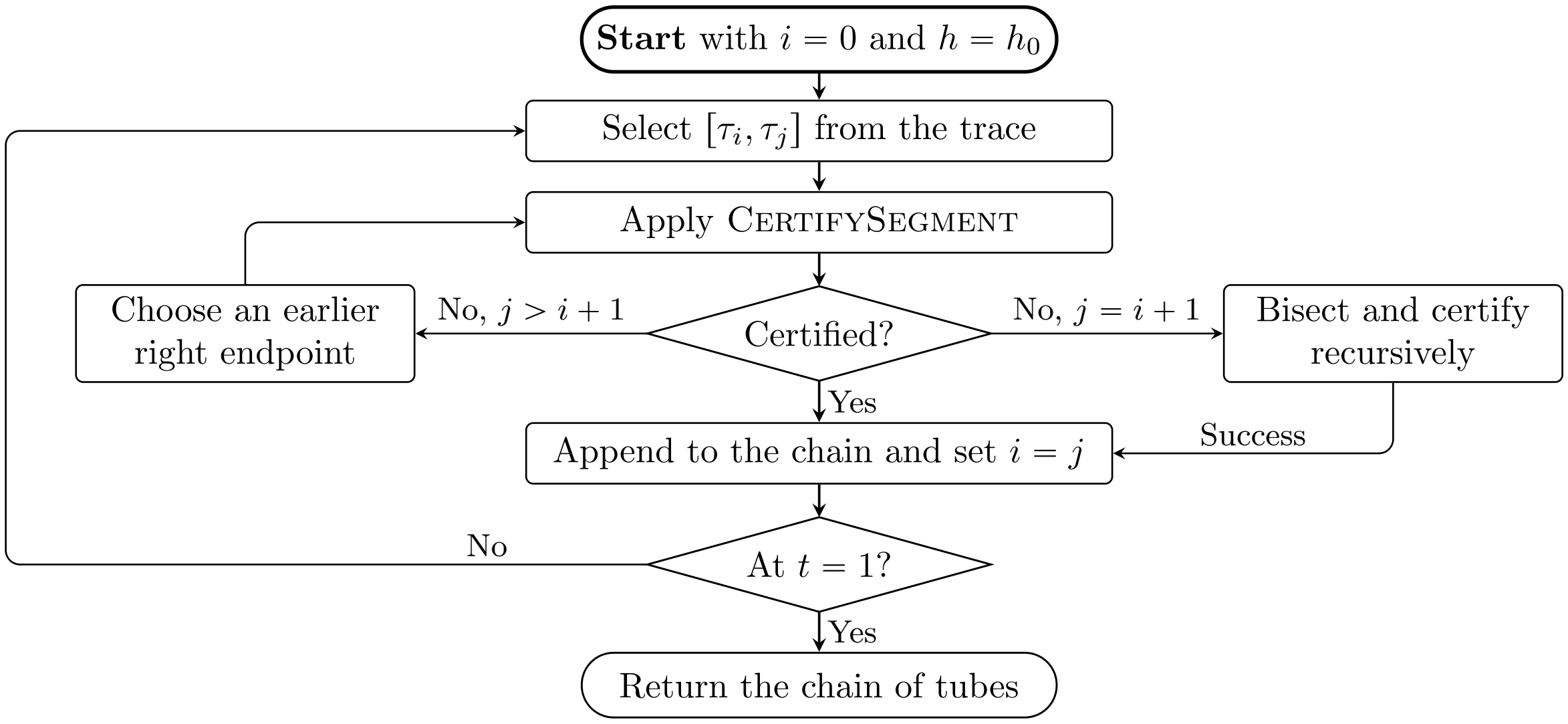

We describe how to construct a tube certificate over a given interval $I=[a,b]$, and we explain how to select the endpoints from the trace and when to introduce additional points. \Cref{fig:certification_overview} shows the control flow of this procedure.

\subsection{Construction of the centerline}\label{sec:centerline}

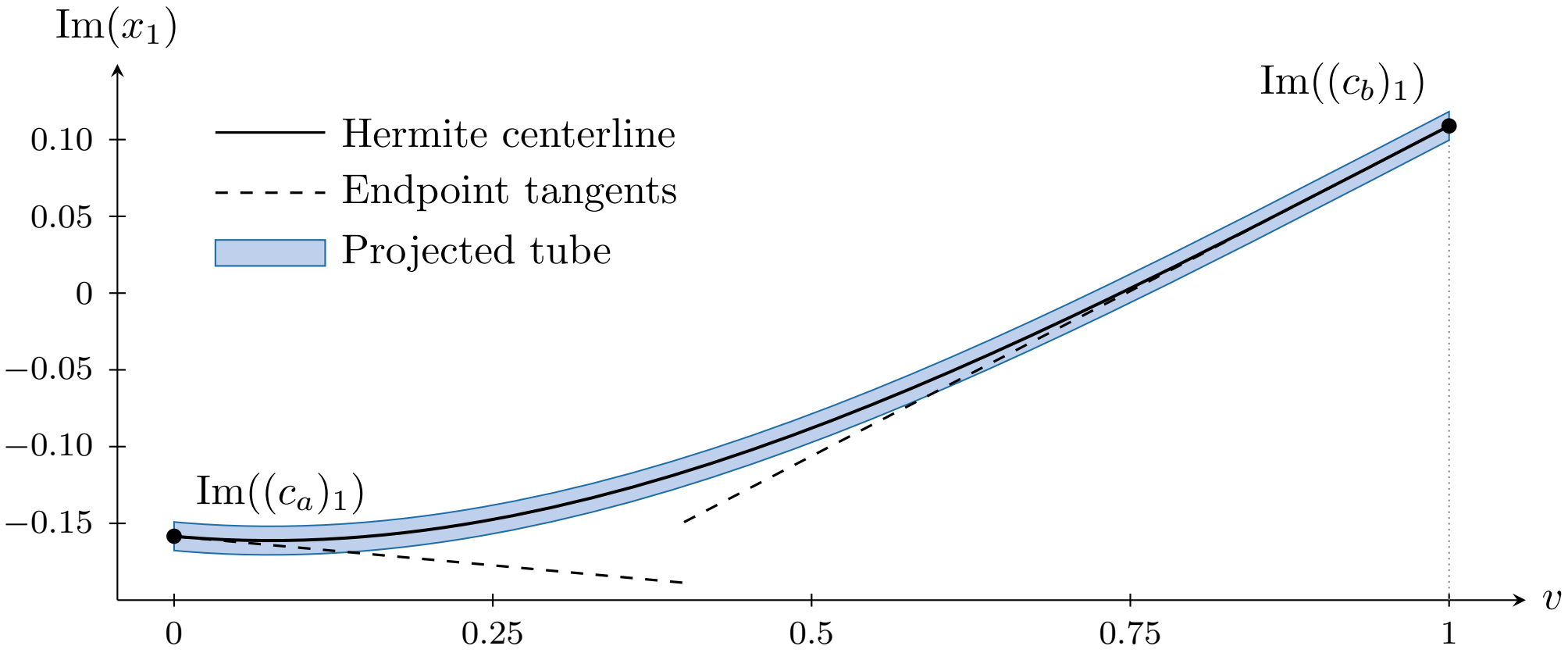
\begin{figure}[htbp]
\centering
\begin{tikzpicture}[font=\small,>=stealth]
\draw[->,thin] (-0.48,0) -- (11.45,0) node[right] {$v$};
\draw[->,thin] (-0.48,0) -- (-0.48,4.54) node[above] {$\mathrm{Im}(x_1)$};
\foreach \z/\val in {0.65/-0.15,1.30/-0.10,1.95/-0.05,2.60/0,3.25/0.05,3.90/0.10}
  \draw[thin] (-0.55,\z) node[left] {\scriptsize $\val$} -- (-0.41,\z);
\foreach \u/\val in {0/0,2.7/0.25,5.4/0.5,8.1/0.75,10.8/1}
  \draw[thin] (\u,0.055) -- (\u,-0.055) node[below] {\scriptsize $\val$};
\draw[black!45,densely dotted] (10.8,0) -- (10.8,4.015634);
\path[fill=RoyalBlue!23,draw=RoyalBlue!80!black,line width=0.38pt]
  (0,0.661890) .. controls (3.6,0.333343) and (7.2,2.272682) .. (10.8,4.136587)
  -- (10.8,3.894681) .. controls (7.2,2.030776) and (3.6,0.091436) .. (0,0.419984) -- cycle;
\draw[black,line width=0.75pt] (0,0.540937) .. controls (3.6,0.212390) and (7.2,2.151729) .. (10.8,4.015634);
\draw[dashed,semithick] (0,0.540937) -- (4.32,0.146680);
\draw[dashed,semithick] (4.32,0.660605) -- (10.8,4.015634);
\fill (0,0.540937) circle (1.85pt) node[above right=2pt] {$\mathrm{Im}((c_a)_1)$};
\fill (10.8,4.015634) circle (1.85pt) node[above left=2pt] {$\mathrm{Im}((c_b)_1)$};
\begin{scope}[shift={(0.35,3.96)}]
\draw[semithick] (0,0) -- (0.93,0) node[right] {Hermite centerline};
\draw[dashed,semithick] (0,-0.51) -- (0.93,-0.51) node[right] {Endpoint tangents};
\filldraw[fill=RoyalBlue!23,draw=RoyalBlue!80!black,thin] (0,-1.13) rectangle (0.93,-0.91);
\node[anchor=west] at (0.93,-1.02) {Projected tube};
\end{scope}
\end{tikzpicture}
\caption{The second tube in \Cref{fig:trace_coarsening} projected onto the imaginary part of the first coordinate. The dashed lines are tangent to the cubic at $v=0$ and $v=1$. The shaded interval at each $v$ has radius $r_1\approx 0.009304$.}
\label{fig:hermite_tube}
\end{figure}

How can we construct an approximation of the solution path from a numerical trace? Since a numerical trace is available, we can use the approximate roots and tangents at both endpoints of an interval to construct a cubic centerline without computing higher-order derivatives. For $s\in\{a,b\}$, we approximate the tangent to the local solution path at $s$ by solving $Df_s(c_s)\dot{c}_s=-\left.\frac{\partial f_t}{\partial t}(c_s)\right|_{t=s}$. With $h=b-a$ and $t=a+hv$, we take the cubic \emph{Hermite interpolant}
\begin{equation}\label{eq:hermite_centerline}
p(v)=(1-v)^2(1+2v)c_a+v^2(3-2v)c_b+hv(1-v)\left((1-v)\dot{c}_a-v\dot{c}_b\right).
\end{equation}
The factor $h$ accounts for the change of parameter, so $p'(0)=h\dot{c}_a$ and $p'(1)=h\dot{c}_b$. \Cref{fig:hermite_tube} shows how the endpoint tangents determine the centerline.

If the endpoint values and tangents are exact and belong to a regular solution path $c^\star(t)$ over $I$, the standard cubic Hermite error bound \cite[p. 40, Eq. (6)]{deBoor2001} gives
\[\max_{v\in[0,1]}\|c^\star(a+hv)-p(v)\|_\infty\leq\frac{h^4}{384}\max_{t\in I}\|(c^\star)^{(4)}(t)\|_\infty.\]
In practice, we construct $p$ from approximate data and use the Bernstein bounds in \Cref{sec:bernstein} to verify $q(I,p,A,r)<1$ without bounding the fourth derivative of $c^\star(t)$.

\subsection{Polynomial preconditioning}\label{sec:preconditioning}

Is an accurate approximation of the solution path sufficient to certify a tube? In \eqref{eq:tube_expansion}, the linear term in $w$ is $(A(v)Df_{a+hv}(p(v))-I_n)w$. Even when $p$ coincides with the solution path and the constant term $A(v)f_{a+hv}(p(v))$ vanishes, this linear term may prevent us from certifying the tube. One might try to achieve $q(I,p,A,r)<1$ by shrinking $r$. However, replacing $r$ by $\lambda r$ with $0<\lambda<1$ scales the contribution of each term of degree $k$ in $w$ to each normalized row sum in \eqref{eq:certification_score} by $\lambda^{k-1}$. Thus, while shrinking the radii reduces the contributions of higher-order terms, it leaves the linear term unchanged and even increases that of the constant term whenever it is nonzero.

Taking $A(v)=Df_{a+hv}(p(v))^{-1}$ would eliminate the linear term wherever the inverse exists. However, the entries of this inverse are in general rational functions of $v$. To use the Bernstein bounds in \Cref{sec:bernstein}, we interpolate the inverse by a polynomial matrix.

For $s\in\{0,\frac{1}{2},1\}$, let $A_s$ approximate $Df_{a+hs}(p(s))^{-1}$. We reuse $A_0$ and $A_1$ from endpoint refinement. Thus, we need only compute $A_{\frac{1}{2}}$ at $p(\frac{1}{2})$ without computing a root of $f_{a+\frac{h}{2}}$. The quadratic interpolant is
\[A(v)=(1-v)A_0+vA_1+4v(1-v)\left(A_{\frac{1}{2}}-\frac{A_0+A_1}{2}\right).\]
We verify the resulting $A$ directly, so the $A_s$ need no separate certification.

For a family of homotopies sharing a fixed solution path, the following example shows that quadratic polynomial preconditioning may reduce the number of tubes by an arbitrarily large factor compared with constant preconditioning.

\begin{example}\label{ex:polynomial_preconditioning}
    Let $K\geq 1$ and consider the homotopy
    \begin{equation*}f_t(x)=\begin{bmatrix}1&Kt\\Kt&1+K^2t^2\end{bmatrix}\begin{bmatrix}x_1-t\\x_2-t^2\end{bmatrix}\end{equation*}
    on $[0,1]$. We write $Df_t$ for its Jacobian with respect to $x$. As $\det Df_t=1$, the unique solution path is $c^\star(t)=\begin{bmatrix}t\\t^2\end{bmatrix}$ for every $K$. Since both $c^\star(t)$ and $\left(Df_t\right)^{-1}$ are quadratic in $t$, with exact endpoint data and inverse samples, the cubic Hermite interpolant and the quadratic preconditioner reproduce these two polynomials exactly. Thus, $A(t)f_t(p(t)+w)=w$ and a single tube certifies the path over $[0,1]$ with $q_{\mathrm{B}}=0$.

    Suppose that $B$ tubes certify the path with a constant preconditioner on each interval. We show that $B>\frac{K^2}{4}$ even if we choose the matrix and the radii separately on each interval. Fix one such interval $I=[a,b]$. Since \eqref{eq:certification_score} takes the supremum of each linear coefficient separately, we may evaluate the first column of $ADf_t-I_2$ at any $s\in I$ and the second at the midpoint of $I$. In the operator norm induced by $\|w\|_r=\max\left\{\frac{|w_1|}{r_1},\frac{|w_2|}{r_2}\right\}$, this gives
    \begin{equation*}\left\|A\begin{bmatrix}1&\frac{K(a+b)}{2}\\Ks&1+\frac{K^2(a+b)^2}{4}\end{bmatrix}-I_2\right\|_r\leq q(I,p,A,r)<1.\end{equation*}
    The matrix to the right of $A$ is nonsingular for every $s\in I$ since otherwise the matrix inside the norm would have an eigenvalue of $-1$. Its determinant is real and continuous in $s$ and equals one at $s=\frac{a+b}{2}$. Hence, at $s=b$ we have $1-\frac{K^2}{4}\left(b^2-a^2\right)>0$. Summing over the $B$ intervals gives $B>\frac{K^2}{4}$.
\end{example}

We study the effect of polynomial preconditioning on the number of tubes and the certification time in \Cref{sec:preconditioning_experiments}. In \Cref{ex:polynomial_preconditioning}, quadratic interpolation recovers the inverse Jacobian exactly. When the quadratic interpolant $A$ fails to yield a tube certificate, we may compute one additional approximate inverse $A_{\frac{1}{4}}$ at $v=\frac{1}{4}$. Let $\omega(v)=v\left(v-\frac{1}{2}\right)(v-1)$. The cubic interpolant is
\[\tilde{A}(v)=A(v)+\frac{\omega(v)}{\omega\left(\frac{1}{4}\right)}\left(A_{\frac{1}{4}}-A\left(\frac{1}{4}\right)\right).\]

\subsection{Selection of radii}\label{sec:radii}

How can we choose the radii? As we saw in \Cref{sec:preconditioning}, shrinking all radii by the same factor reduces the contributions of higher-order terms but increases the contribution of any nonzero constant term. Let $e_j$ be the $j$th standard basis vector. In \eqref{eq:certification_score}, the linear terms contribute $\sum_{j=1}^n\frac{r_j}{r_i}\sup_{v\in[0,1]}|a_{i,e_j}(v)|$ to the $i$th normalized row sum. Uniform scaling leaves all these ratios unchanged. Increasing $r_i$ alone can reduce the linear contribution in row $i$ but can increase it in other rows. Therefore, we choose a radius for each coordinate and update the radii jointly.

To link the tube to the roots at its endpoints, we require $c_a+P_{s_a}\subset \mathcal{T}(0)$ and $c_b+P_{s_b}\subset \mathcal{T}(1)$. Since $p(0)=c_a$ and $p(1)=c_b$, these inclusions hold precisely when $r\geq\max\{s_a,s_b\}$ where maxima and inequalities between vectors are taken componentwise. We choose $r^{(0)}\geq\max\{s_a,s_b\}$ and only increase the radii thereafter.

For fixed $p$ and $A$, let
\[G_i(r)=\sum_\beta\left(\max_k|b_{i,\beta,k}|\right)r^\beta.\]
The Bernstein test $q_{\mathrm{B}}(I,p,A,r)<1$ is equivalent to $G(r)<r$. Since $G_i$ is a polynomial with nonnegative coefficients, it is nondecreasing in every radius. Thus, if $G_i(r)\geq r_i$, any $w\geq r$ satisfying $G(w)<w$ must satisfy $w_i>G_i(r)$. This suggests the following iteration, with $0<\rho<1$, to allow for a margin in the update.
\begin{equation}\label{eq:radius_update}
r^{(k+1)}=\max\left\{r^{(k)},\frac{G(r^{(k)})}{\rho}\right\}.
\end{equation}

\begin{lem}\label{lem:radius_search}
Suppose that $G(w)\leq\rho w$ for some $w\geq r^{(0)}>\boldsymbol{0}$. In exact arithmetic, the iteration \eqref{eq:radius_update} yields $G(r^{(k)})<r^{(k)}$ for some finite $k$.
\end{lem}
\begin{proof}
If $r^{(k)}\leq w$, then $G(r^{(k)})\leq G(w)\leq\rho w$. Hence, $r^{(k)}\leq r^{(k+1)}\leq w$ by induction. The sequence converges to a limit $r^\star$ satisfying $G(r^\star)\leq\rho r^\star<r^\star$ by continuity. The strict inequality $G(r^{(k)})<r^{(k)}$ therefore holds for all sufficiently large $k$.
\end{proof}

Starting from $r^{(0)}$, \Cref{alg:find_radii} uses \eqref{eq:radius_update} to search for radii $r$ satisfying $G(r)<r$. If no such $r$ exists, the iteration continues indefinitely. To ensure termination, we limit the search to $L$ tests. Failure means only that none of the first $L$ candidates satisfies $G(r)<r$.

\begin{algorithm}[htbp]
\caption{\textsc{FindRadii}}\label{alg:find_radii}
\begin{algorithmic}[1]
\REQUIRE $G$, initial radii $r^{(0)},0<\rho<1$, and a maximum number of tests $L$
\STATE $r=r^{(0)}$
\FOR{$k=1,\dots,L$}
\IF{$G(r)<r$}
\RETURN $r$
\ENDIF
\STATE $r=\max\left\{r,\frac{G(r)}{\rho}\right\}$
\ENDFOR
\RETURN failure
\end{algorithmic}
\end{algorithm}

\subsection{Verification of tube certificates}\label{sec:segment}

Do we need to compute all the coefficients in \eqref{eq:tube_expansion} explicitly to find and verify the radii? Let $d$ be the maximum total degree in $x$ among the components of $f_t$ treating $t$ as a parameter. Each equation then contains at most $\binom{n+d}{d}$ monomials in $w$. For each monomial $w^\beta$ in the $i$th equation, we would have to sum all contributions to its coefficient $a_{i,\beta}(v)$ and express this polynomial in $v$ in the Bernstein basis. We can often avoid this computation for higher-order terms. The key is to distinguish the bounds needed to propose radii from those needed to verify them.

For fixed $p$ and $A$, we choose to compute explicitly only the coefficients of $w^\beta$ with $|\beta|\leq 2$ at the outset. We call the vector of coefficients $a_\beta(v)$ a \emph{column}. Let $S$ index the columns computed so far and define $G_S$ by $(G_S)_i(r)=\sum_{\beta\in S}\left(\max_k|b_{i,\beta,k}|\right)r^\beta$. We apply \Cref{alg:find_radii} to $G_S$ to propose radii. Since $G_S(r)\leq G(r)$, the inequality $G_S(r)<r$ alone does not certify the tube.

For fixed $p$ and $A$, however, $G_S$ may show that $G(r)<r$ has no positive solution. For instance, if row $i$ of $G_S$ contains $\delta r_i^2$ with $\delta>0$, then any $r$ satisfying $G(r)<r$ must satisfy
\[\delta r_i^2\leq (G_S)_i(r)\leq G_i(r)<r_i.\]
Since $r_i>0$, dividing by $r_i$ gives the necessary condition $r_i<\frac{1}{\delta}$. Starting from $\ell^{(0)}=\boldsymbol{0}$, we compute $\ell^{(k+1)}=G_S(\ell^{(k)})$. By monotonicity, every $r$ satisfying $G(r)<r$ also satisfies $\ell^{(k)}<r$ for all $k$. Thus, if $\ell_i^{(k)}\geq\frac{1}{\delta}$, we can stop without computing the remaining columns.

To verify the proposed radii, we must account for every omitted column. Since $S$ includes all indices of degree at most two, every omitted column has $|\beta|\geq 3$. By \eqref{eq:certification_score}, it suffices to bound $\sup_{v\in[0,1]}|a_{i,\beta}(v)|$ for each $i$ and $\beta\notin S$. How can we obtain these bounds without explicitly forming the polynomials $a_{i,\beta}(v)$?

Since each $p_j$ is a polynomial of degree at most three in $v$, expanding $f_{a+hv}(p(v)+w)$ generally requires polynomial multiplications in $v$. We can avoid some of these multiplications by bounding the individual terms before completing the substitution. Taking absolute values before adding the terms, however, may give a looser bound because we lose cancellations.

In our algorithm, we postpone the substitution for $x_n$. We substitute $x_j=p_j(v)+w_j$ for $j=1,\dots,n-1$ and write
\[f_{a+hv}\left(\begin{bmatrix}p_1(v)+w_1\\\vdots\\p_{n-1}(v)+w_{n-1}\\x_n\end{bmatrix}\right)=\sum_{\alpha,k}g_{\alpha,k}(v)(w')^\alpha x_n^k\]
where $w'$ consists of the first $n-1$ coordinates of $w$. For each $\beta=(\alpha,j)$ with $|\beta|\geq 3$, we can now either compute $a_\beta(v)$ explicitly or bound it using only bounds on the individual factors. To compute it explicitly, we substitute $x_n=p_n(v)+w_n$ and apply the binomial theorem to obtain
\[a_\beta(v)=A(v)\sum_{k\geq j}\binom{k}{j}g_{\alpha,k}(v)p_n(v)^{k-j}.\]

For an omitted column, we instead bound each factor in this expression. Let $\mathcal{B}(g)$ denote the largest modulus of the Bernstein coefficients of $g$ on $[0,1]$, applied entrywise to vectors and matrices. For $\beta\notin S$, the triangle inequality gives the componentwise bound
\[\sup_{v\in[0,1]}|a_\beta(v)|\leq\mathcal{B}(A)\sum_{k\geq j}\binom{k}{j}\mathcal{B}(g_{\alpha,k})\mathcal{B}(p_n)^{k-j}.\]

Let $\tilde{G}$ be obtained by adding to $G_S$ the right-hand side of this bound multiplied by $r^\beta$ for each $\beta\notin S$. Then, $q(I,p,A,r)\leq\max_{1\leq i\leq n}\frac{\tilde{G}_i(r)}{r_i}$. Thus, $\tilde{G}(r)<r$ suffices to certify the tube. If $S$ contains all column indices, then $\tilde{G}=G$. If the bound is too large, we can recover cancellations by forming selected columns before taking absolute values. We give priority to columns with the largest contribution to any normalized row sum at the proposed radii.

\Cref{alg:certify_segment} combines these steps on a fixed interval $I$. We use floating-point arithmetic to propose radii and rigorous bounds to verify both $\tilde{G}(r)<r$ and $r\geq\max\{s_a,s_b\}$ as in \Cref{sec:radii}. We return a certificate only if both checks succeed. Failure leaves open whether the two roots lie on the same solution path.

\begin{algorithm}[htbp]
\caption{\textsc{CertifySegment}}\label{alg:certify_segment}
\begin{algorithmic}[1]
\REQUIRE $I=[a,b]$, endpoint data, $\rho$ and $L$
\STATE Construct $p$ as in \Cref{sec:centerline} and choose $r^{(0)}$ as in \Cref{sec:radii}.
\FOR{$g=2,3$}
\STATE Construct the degree-$g$ interpolant $A$ as in \Cref{sec:preconditioning}.
\IF{a required approximate inverse cannot be computed}
    \RETURN failure
\ENDIF
\STATE $S=\{\beta\mid |\beta|\leq 2\}$
\LOOP
\STATE Compute $G_S$ and call $\textsc{FindRadii}(G_S,r^{(0)},\rho,L)$.
\IF{no radii are returned and either all columns are computed or the partial sum rules out the Bernstein test}
\STATE Exit the inner loop.
\ENDIF
\STATE Form or update $\tilde{G}$.
\IF{radii $r$ were returned}
    \STATE Verify $r$.
    \IF{verification succeeds}
        \RETURN $(I,p,A,r)$
    \ENDIF
    \STATE Call $\textsc{FindRadii}(\tilde{G},r^{(0)},\rho,L)$.
    \IF{this call returns radii $r$}
        \STATE Verify $r$.
        \IF{verification succeeds}
            \RETURN $(I,p,A,r)$
        \ENDIF
    \ENDIF
\ENDIF
\IF{all columns are computed}
\STATE Exit the inner loop.
\ENDIF
\STATE Add selected remaining indices to $S$.
\ENDLOOP
\ENDFOR
\RETURN failure
\end{algorithmic}
\end{algorithm}

\subsection{Trace coarsening and subdivision}\label{sec:coarsening_subdivision}

\begin{figure}[htbp]
\centering
\begin{tikzpicture}[x=0.057\linewidth,y=1cm,font=\small]
\def\chtnodes{0/0.32/0,0.6200827/0.5392432/1,1.6019079/0.8617001/2,2.8051721/1.2044363/3,4.0192173/1.514451/4,5.4808129/1.8366665/5,7.2382638/2.1371038/6,9.6955788/2.4087939/7,13.256474/2.5743502/8,15/2.5907061/9}
\foreach \dy in {0,-3.58}{
    \begin{scope}[yshift=\dy cm]
    \draw[->,thin] (-0.34,0) -- (15.55,0) node[right] {$t$};
    \draw[thin] (-0.34,0) -- (-0.34,2.75);
    \foreach \z/\val in {0.32/1,2.07/2}{\draw[thin] (-0.40,\z) node[left] {\scriptsize $\val$} -- (-0.28,\z);}
    \node[rotate=90] at (-1.18,1.3) {$\mathrm{Re}(x)$};
    \end{scope}
}
\node[anchor=west] at (0,2.55) {\textbf{(a)} Numerical trace};
\draw[black!55,dashed,semithick] (0,0.32) -- (0.6200827,0.5392432) -- (1.6019079,0.8617001) -- (2.8051721,1.2044363) -- (4.0192173,1.514451) -- (5.4808129,1.8366665) -- (7.2382638,2.1371038) -- (9.6955788,2.4087939) -- (13.256474,2.5743502) -- (15,2.5907061);
\foreach \u/\z/\idx in \chtnodes {
    \draw[black!32,densely dotted] (\u,0) -- (\u,\z);
    \fill (\u,\z) circle (1.7pt);
    \draw (\u,0.045) -- (\u,-0.045) node[below] {$\tau_{\idx}$};
}
\begin{scope}[yshift=-3.58cm]
\node[anchor=west] at (0,2.55) {\textbf{(b)} Certified path};
\def\chtends{0/0.32/0,1.6019079/0.8617001/1,5.4808129/1.8366665/2,13.256474/2.5743502/3,15/2.5907061/4}
\foreach \u/\z/\idx in \chtends {
    \draw[black!45,densely dotted] (\u,0) -- (\u,\z);
    \draw (\u,0.045) -- (\u,-0.045) node[below] {$t_{\idx}$};
}
\path[fill=RoyalBlue!24,draw=RoyalBlue!85!black,line width=0.32pt] (0,0.3232561) .. controls (0.5339693,0.5101453) and (1.0679386,0.7014932) .. (1.6019079,0.8649562) -- (1.6019079,0.8584441) .. controls (1.0679386,0.694981) and (0.5339693,0.5036332) .. (0,0.3167439) -- cycle;
\draw[black,line width=0.42pt] (0,0.32) .. controls (0.5339693,0.5068893) and (1.0679386,0.6982371) .. (1.6019079,0.8617001);
\path[fill=RoyalBlue!24,draw=RoyalBlue!85!black,line width=0.32pt] (1.6019079,0.8779823) .. controls (2.8948762,1.2737962) and (4.1878446,1.5964927) .. (5.4808129,1.8529486) -- (5.4808129,1.8203843) .. controls (4.1878446,1.5639284) and (2.8948762,1.2412319) .. (1.6019079,0.845418) -- cycle;
\draw[black,line width=0.42pt] (1.6019079,0.8617001) .. controls (2.8948762,1.2575141) and (4.1878446,1.5802105) .. (5.4808129,1.8366665);
\path[fill=RoyalBlue!24,draw=RoyalBlue!85!black,line width=0.32pt] (5.4808129,1.8501756) .. controls (8.0726999,2.3642677) and (10.6645869,2.5385763) .. (13.256474,2.5878594) -- (13.256474,2.560841) .. controls (10.6645869,2.511558) and (8.0726999,2.3372494) .. (5.4808129,1.8231573) -- cycle;
\draw[black,line width=0.42pt] (5.4808129,1.8366665) .. controls (8.0726999,2.3507586) and (10.6645869,2.5250672) .. (13.256474,2.5743502);
\path[fill=RoyalBlue!24,draw=RoyalBlue!85!black,line width=0.32pt] (13.256474,2.5743623) .. controls (13.8376493,2.585413) and (14.4188247,2.5902509) .. (15,2.5907182) -- (15,2.590694) .. controls (14.4188247,2.5902267) and (13.8376493,2.5853888) .. (13.256474,2.5743381) -- cycle;
\draw[black,line width=0.42pt] (13.256474,2.5743502) .. controls (13.8376493,2.5854009) and (14.4188247,2.5902388) .. (15,2.5907061);
\foreach \u/\z/\idx in \chtnodes {\draw[fill=white,thin] (\u,\z) circle (1.65pt);}
\foreach \u/\z/\idx in \chtends {\fill (\u,\z) circle (1.8pt);}
\draw[black!50,thin] (5.28,1.66) rectangle (5.68,2.01);
\draw[black!45,thin] (5.68,1.66) -- (9.33,1.57);
\fill[white] (9.33,0.31) rectangle (14.37,1.57);
\path[fill=RoyalBlue!24,draw=RoyalBlue!85!black,line width=0.32pt] (9.33,0.9122242) .. controls (10.17,1.0120141) and (11.01,1.1112117) .. (11.85,1.2098183) -- (11.85,0.6701817) .. controls (11.01,0.5715751) and (10.17,0.4723775) .. (9.33,0.3725876) -- cycle;
\draw[black,line width=0.42pt] (9.33,0.6424059) .. controls (10.17,0.7421958) and (11.01,0.8413934) .. (11.85,0.94);
\path[fill=RoyalBlue!24,draw=RoyalBlue!85!black,line width=0.32pt] (11.85,1.163866) .. controls (12.69,1.2624726) and (13.53,1.3603249) .. (14.37,1.4574283) -- (14.37,1.0096963) .. controls (13.53,0.9125929) and (12.69,0.8147406) .. (11.85,0.716134) -- cycle;
\draw[black,line width=0.42pt] (11.85,0.94) .. controls (12.69,1.0386066) and (13.53,1.1364589) .. (14.37,1.2335623);
\draw[black!60,thin] (9.33,0.31) rectangle (14.37,1.57);
\fill (11.85,0.94) circle (1.5pt);
\node[anchor=north west,font=\scriptsize] at (9.35,1.57) {Detail at $t_2$};
\end{scope}
\end{tikzpicture}
\caption{Trace coarsening in \texttt{CertifiedHomotopyTracking.jl} for $f_t=(1-t)\frac{1+i}{2}G+tF$ with $G=\begin{bmatrix}x^2-1&y^2-1\end{bmatrix}^\top,F=\begin{bmatrix}x^2+3y-4&y^2+3\end{bmatrix}^\top$ and start root $\begin{bmatrix}1&-1\end{bmatrix}^\top$. Four tubes span $2,3,3$ and $1$ numerical steps, respectively. Open circles mark samples skipped as boundaries. The inset shows the projected tubes for $|t-t_2|\leq 0.006$.}
\label{fig:trace_coarsening}
\end{figure}
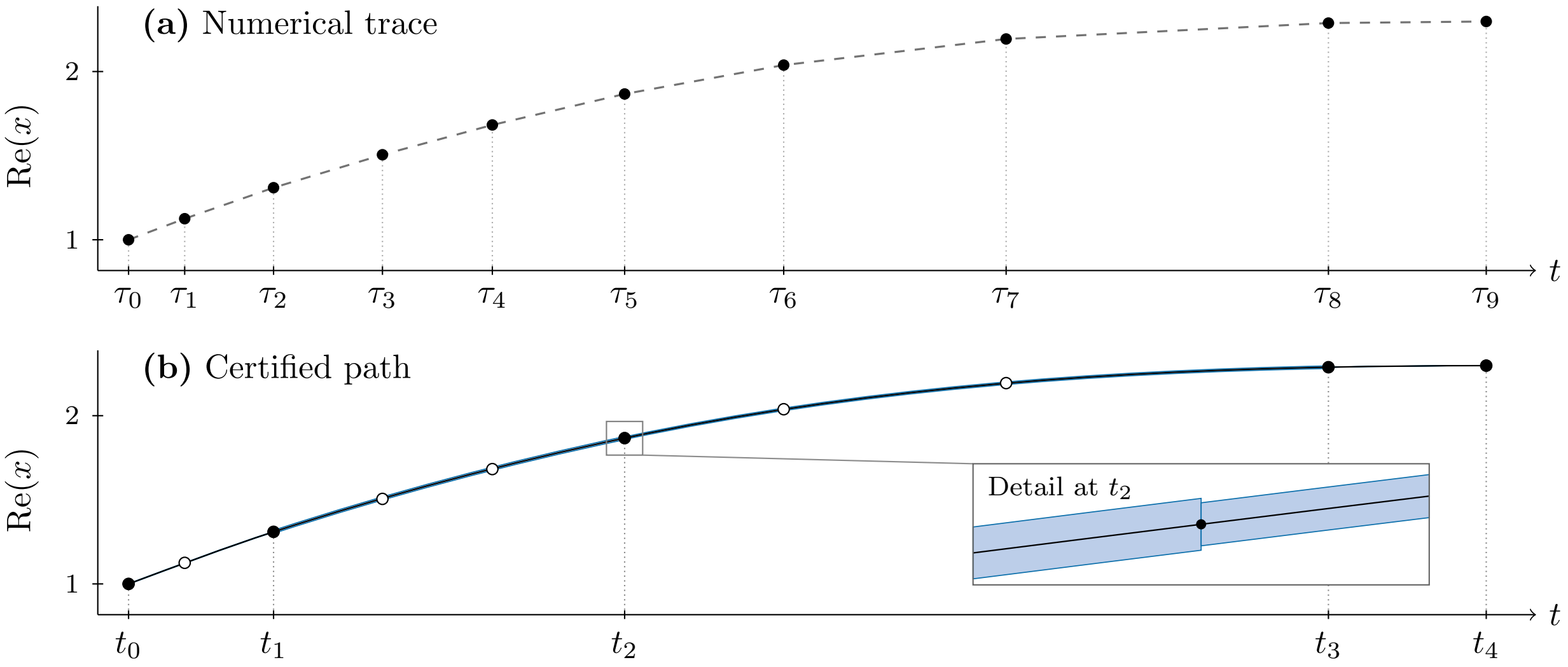

Do we need to certify every step of the numerical tracker? Since the entire trace is available, we can apply \Cref{alg:certify_segment} to any two nodes, even if they are not consecutive. A single tube over $[\tau_i,\tau_j]$ with $j>i+1$ covers $j-i$ numerical steps. We call this \emph{trace coarsening}. Conversely, if we cannot certify a single step with one tube, we may need to introduce new nodes by \emph{binary subdivision}. \Cref{fig:trace_coarsening} shows how four tubes cover nine numerical steps.

We begin with the start root of $f_0$. Whenever we accept a tube over $[a,b]$, we reuse $c_b+P_{s_b}$ at the left endpoint of the next tube. As explained in \Cref{sec:tube_certificate}, this ensures that consecutive tubes share a root. Overlap of their endpoint sections alone would not suffice since the two sections could contain distinct roots.

Suppose we have certified the path up to $\tau_i$. Given a target length $h$, initially $h=h_0>0$, we choose the node $\tau_j$ closest to $\min\{\tau_i+h,1\}$ among all $j>i$, breaking ties in favor of the smaller index. If \Cref{alg:certify_segment} succeeds on $[\tau_i,\tau_j]$, we advance to $\tau_j$ and set the next target length to $2(\tau_j-\tau_i)$.

If the attempt fails and $j>i+1$, we can still shorten the interval using a node already in the trace. We keep the left endpoint $\tau_i$ and set $h=\min\left\{\frac{\tau_j-\tau_i}{2},\tau_{j-1}-\tau_i\right\}$. The second term ensures that the next right endpoint is at most $\tau_{j-1}$. Thus, each failed merge strictly decreases the right index until we either certify a tube or reach the adjacent node $\tau_{i+1}$.

A new node is introduced only when an attempt in the interval $[\tau_i, \tau_{i+1}]$ fails. For a failed interval $[a,b]$ with centerline $p$, we use $p(\frac{1}{2})$ as the initial approximation to a root at the midpoint $\frac{a+b}{2}$. We refine and certify this root once and use the resulting enclosure for both halves of $[a,b]$. We apply \Cref{alg:certify_segment} to each half and recursively bisect only those halves for which the test fails. The new nodes do not alter the original trace. Once a chain of tubes covers $[\tau_i,\tau_{i+1}]$, we advance to $\tau_{i+1}$ and retain $\tau_{i+1}-\tau_i$ as the next target length.

How do we handle intermediate trace points when merging numerical steps? In \emph{lazy mode}, we certify roots at candidate endpoints on demand and cache their enclosures. A successful merge certifies the continuation between the endpoints but makes no claim about the intermediate samples. In \emph{eager mode}, we certify a root of $f_{\tau_i}$ for every $i=0,\dots,N$. To accept a tube $\mathcal{T}$ over $[\tau_i,\tau_j]$, we additionally require $c_{\tau_k}+P_{s_{\tau_k}}\subset \mathcal{T}\left(\frac{\tau_k-\tau_i}{\tau_j-\tau_i}\right)$ for every $i<k<j$. By uniqueness in each section, the roots certified at these nodes lie on the same solution path.

\Cref{alg:certify_trace} summarizes the procedure. We return failure if a required root cannot be certified or if an interval at the prescribed depth limit $d_{\max}$ still requires subdivision.

\begin{algorithm}[htbp]
\caption{\textsc{CertifyTrace}}\label{alg:certify_trace}
\begin{algorithmic}[1]
\REQUIRE Numerical trace $(\tau_i,\tilde{c}_i)_{i=0}^N$, certified starting root, mode, $h_0>0,d_{\max},\rho$ and $L$
\ENSURE A chain of connected tube certificates covering $[0,1]$ or failure
\STATE Initialize an empty chain and set $i=0$ and $h=h_0$.
\IF{eager mode}
    \STATE Certify the roots at all trace nodes.
    \IF{any root certification fails}
        \RETURN failure
    \ENDIF
\ENDIF
\WHILE{$i<N$}
    \STATE Choose $j>i$ minimizing $|\tau_j-\min\{\tau_i+h,1\}|$, breaking ties in favor of the smaller index.
    \IF{lazy mode}
        \STATE Retrieve or certify and cache the root enclosure at $\tau_j$.
        \IF{certification fails}
            \RETURN failure
        \ENDIF
    \ENDIF
    \STATE Set $a=\tau_i$ and $b=\tau_j$.
    \STATE Apply \Cref{alg:certify_segment} to $[a,b]$ with the additional interior inclusions in eager mode.
    \IF{the attempt succeeds}
        \STATE Append the tube to the chain and set $h=2(b-a)$ and $i=j$.
    \ELSIF{$j>i+1$}
        \STATE $h=\min\left\{\frac{b-a}{2},\tau_{j-1}-a\right\}$
    \ELSE
        \STATE Bisect $[a,b]$ recursively as described above, starting at depth zero.
        \IF{subdivision fails}
            \RETURN failure
        \ENDIF
        \STATE Append the resulting tubes to the chain and set $h=b-a$ and $i=j$.
    \ENDIF
\ENDWHILE
\RETURN the chain
\end{algorithmic}
\end{algorithm}

\subsection{Projective certification}\label{subsec:projective_certification}
What if the solution path is difficult to approximate in affine coordinates? To illustrate the effect of a change of coordinates, consider $f_t(x)=(t+\epsilon)x-1$ with $\epsilon>0$. The derivative of $c^\star(t)=\frac{1}{t+\epsilon}$ at $t=0$ has magnitude $\frac{1}{\epsilon^2}$, yet in the coordinate $y=\frac{1}{x}$ the path is simply $y(t)=t+\epsilon$.

We homogenize each equation of $f_t$ with respect to $x$ only, using $X_0$ as the homogenizing variable. In the chart $X_j=1$, the remaining $n$ coordinates satisfy a system of $n$ polynomial equations. We express the numerical samples in this chart and apply the same tube construction without retracking the path.

We may change charts at a trace node shared by two consecutive tubes. To verify that the two tubes share the same projective root at this node, we transform a certified enclosure of the root in one chart into the other chart and check that it lies within the region where the other root is unique. It suffices to verify this inclusion in either direction.

The resulting chain certifies a projective solution path. To certify that the path remains in the original affine chart, we additionally verify that $X_0\neq 0$ throughout each tube constructed in a different chart.

\section{Implementation details}\label{sec:implementation}

The Julia package \texttt{CertifiedHomotopyTracking.jl} implements the algorithms in \Cref{sec:posteriori}. The package continues to support direct certified tracking \cite{DuffLee2024,guillemot2025certified,GuillemotLairez2024} through \texttt{track\_path}, which uses Taylor predictors and Krawczyk tests. We explain how we represent $f_t$ and which computations we can reuse across candidate intervals and solution paths.

\subsection{Polynomial representation and evaluation}\label{sec:representation}

To refine a node and compute its tangent, we evaluate $f_t,Df_t$ and $\frac{\partial f_t}{\partial t}$. We use \texttt{Symbolics.jl} \cite{GowdaEtAl2022} to generate straight-line programs for these evaluations. In particular, we can evaluate a product of polynomials in factored form and reuse common subexpressions without expanding the product. We also use the straight-line program for $Df_t$ to compute the approximate inverses in \Cref{sec:preconditioning}.

To compute the columns in \Cref{sec:segment}, we evaluate the same straight-line program for $f_t$ once on the generators of a polynomial ring in $x_1,\dots,x_n,t$. For each term in the resulting expansion, we store the equation index, the exponents of $x_1,\dots,x_n$ and $t$, and an enclosure of the coefficient. We reuse this table for all candidate intervals and all starting roots of the same homotopy. Even for sparse input, we enumerate all multi-indices $\beta$ with $|\beta|\leq d$ to index the columns. Thus, a short straight-line program for $f_t$ may give rise to many column indices.

For each candidate interval, we use the table of terms to compute the polynomials $g_{\alpha,k}(v)$ in \Cref{sec:segment}. Postponing the substitution for $x_n$ allows us to form only the requested columns of $f_{a+hv}(p(v)+w)$. If we retry the interval with a cubic preconditioner, we reuse these columns since $p$ is unchanged.

\subsection{Numerical computation and rigorous verification}\label{sec:arithmetic}

\texttt{Nemo.jl} \cite{FiekerEtAl2017} provides access to real and complex ball arithmetic in \texttt{Arb} \cite{Johansson2017}. To avoid intermediate floating-point rounding, we construct balls directly from exact rational coefficients. We interpret the floating-point times in the numerical trace as exact dyadic rationals. All computations involving the selection and subdivision of intervals use exact rational arithmetic.

At each requested node, we refine the numerical approximation and certify a root using the Krawczyk operator \cite{BreidingRoseTimme2023,BurrLeeLeykin2019} and Moore box refinement \cite{GuillemotLairez2024}. The box centered at $c_t$ is a product of complex squares of half-width $s$. We require the Krawczyk image to lie in the concentric box of half-width $\frac{s}{8}$.

For a tube over $[a,b]$, we include the entire box at each required node. Since each square lies in a disk of radius $2s$, we require $|p_i(v)-(c_t)_i|+2s<r_i$ for each $i$ at $v=\frac{t-a}{b-a}$. We take the largest computed upper bound on the left-hand side over the required nodes as a lower bound on $r_i$. In eager mode, this includes all interior trace nodes.

For \Cref{alg:find_radii}, we round the coefficient bounds in $G_S$ or $\tilde{G}$ upwards to \texttt{Float64} and perform the updates in \eqref{eq:radius_update} in floating-point arithmetic. We recheck the proposed radii using ball arithmetic. In particular, even when $G_S$ yields the proposal, \Cref{alg:certify_segment} accepts it only after verifying $\tilde{G}(r)<r$ and the node inclusions. Thus, rounding errors in the search may cause us to miss admissible radii but cannot cause us to accept an invalid tube.

\subsection{Implementation parameters and adaptive strategies}\label{sec:parameters}

\Cref{tab:parameters} lists the default settings for polynomial inputs. For each coordinate $i$, we compute an upper bound on $|p_i(v)-(c_t)_i|+2s$ at both endpoints of $[a,b]$ and, in eager mode, at every interior trace node. Here, $v=\frac{t-a}{b-a}$ and $s$ is the half-width of the Moore box at $t$. To ensure strict inclusion of these boxes, we start \Cref{alg:find_radii} with $r_i^{(0)}$ set to $1.0001$ times the largest of these bounds. If the first search fails, we restart from the same radii with $\rho$ equal to the largest \texttt{Float64} below one. In either search, we submit a candidate for verification when the largest normalized row sum is at most $\rho(1+10^{-10})$. We stop the search if an updated radius exceeds $10^3$ or is not finite. The tolerance applies only to the proposal.

\begin{table}[htbp]
\centering
\caption{Default settings for a posteriori certification.}\label{tab:parameters}
\begin{tabular}{@{}ll@{}}
\hline
Parameter & Value \\
\hline
Working precision for ball arithmetic & $256$ bits \\
Initial half-width of a Moore box & $10^{-8}$ \\
Maximum number of Newton corrections per node & $48$ \\
Maximum number of radius reductions per node & $48$ \\
Target values of $\rho$ for the radius search & $0.999$ and $1-2^{-53}$ \\
Maximum number $L$ of candidate radius vectors tested per $\rho$ & $600$ \\
Maximum number of iterations to rule out admissible radii using $G_S$ & $500$ \\
Initial target length $h_0$ & $0.1$ \\
Maximum bisection depth $d_{\max}$ & $8$ \\
Node certification & Lazy \\
Trace coarsening & Enabled, serial \\
Certification chart & \texttt{:auto} \\
\hline
\end{tabular}
\end{table}

When enlarging $S$ in \Cref{alg:certify_segment}, we double the number of explicitly computed columns of degree at least two, up to the number available. If $G_S$ yields no radii, we rank the remaining columns as in \Cref{sec:segment} using $1.001$ times the lower bounds on the radii.

With the default setting \texttt{certification\_chart=:auto}, we first attempt to certify the path in the original affine chart. If node certification fails or bisection reaches $d_{\max}$ without success, we retry once on the same trace if the following rule selects a different chart. At each endpoint of a numerical step, we divide the moduli of the homogeneous coordinates by their maximum. We assign each coordinate the smaller of its two normalized values. Starting with $X_0=1$, we switch to the chart of the highest-scoring coordinate only if its score exceeds $1.5$ times that of the current coordinate. We coarsen consecutive steps in the same chart. To verify $X_0\neq 0$ as in \Cref{subsec:projective_certification}, we bisect the range of $v$ as needed to depth eight. This affects only the evaluation of $X_0$.

With \texttt{threading=true}, CHT divides a sufficiently long trace within each chart into at most \texttt{ntasks} blocks. We certify the shared boundary nodes before coarsening the blocks independently in parallel. If a block fails, we discard the partial chains and retry serially without imposing the block boundaries. The fixed precision and finite limits in \Cref{tab:parameters} do not guarantee successful certification on every regular path.

\subsection{Certificate storage and independent verification}\label{sec:storage}

CHT provides a verifier that, given $f_t$ and the starting point, checks a chain of tube certificates without repeating the numerical tracking, node refinement, or radius search. The current file format supports polynomial systems in the original affine chart.

For a chain of $B$ tubes, we store the $B+1$ boundary nodes, recording each shared node only once. At each node, we store $t,c_t$ and the half-width $s$ of the Moore box in \Cref{sec:arithmetic}. We record the real and imaginary parts of the coordinates of $c_t$ as exact dyadic rationals. For each tube, we store $r$, the interpolation degree $g$ of $A$ and the indices $\beta\in S$ with $|\beta|\geq 3$ from \Cref{sec:segment}. To keep the certificate compact, we omit the coefficients of $p$ and $A$ and the bounds used to accept the tube. The verifier can recompute these quantities independently using $f_t$ and the stored data.

The verifier checks that the boundary times strictly increase from $0$ to $1$, that the first box contains the supplied starting point, and that each stored box passes the Krawczyk test in \Cref{sec:arithmetic}. For each tube, it recomputes the endpoint tangents, constructs $p$ by \eqref{eq:hermite_centerline} and interpolates $A$ as in \Cref{sec:preconditioning}. It checks that the endpoint sections contain the corresponding Moore boxes. Since consecutive tubes contain the same Moore box at their common endpoint, the roots in the two sections agree by uniqueness.

The stored indices determine how the verifier bounds the columns in \eqref{eq:tube_expansion}, not which columns it checks. The verifier uses repeated synthetic division to substitute $x_i=p_i(v)+w_i$ for $i=1,\dots,n-1$. In the last substitution it forms the columns of degree at most two and the listed higher-order columns explicitly. It bounds every other contribution by the triangle inequality as in \Cref{sec:segment}. It then checks $\tilde{G}(r)<r$ at the stored radii. Thus, even an empty list requires a bound on all higher-order terms. The verifier shares the compiled system and ball arithmetic with the generator, but implements the coefficient bounds separately and does not call \Cref{alg:certify_segment}. Note that the resulting bounds may differ from those obtained during certification, but it suffices that they satisfy $\tilde{G}(r)<r$ at the stored radii.

In eager mode, we can also store the interior trace nodes of each tube. The verifier checks their time order and whether their Moore boxes are included in the corresponding tube sections. This certifies that the roots at the recorded nodes lie on the path.

The same approach could form the basis of a general certificate checker in a proof assistant such as Lean (see \Cref{sec:outlook}).

\section{Experiments}\label{sec:experiments}

We investigate the computational cost of a posteriori certification and compare it with direct certified tracking. In particular, we examine how the number of tubes and the running time depend on the numerical trace and the construction of tube certificates.\footnote{The experimental data and code are available at \url{https://github.com/klee669/CertifiedHomotopyTracking.jl/tree/paper-experiments-v1/paper}.}

\subsection{Setup and benchmark problems}\label{sec:experimental_setup}

We generate numerical traces with \texttt{HomotopyContinuation.jl} (HC, version 2.21.0) \cite{BreidingTimme2018} and certify them with \texttt{CertifiedHomotopyTracking.jl}. We use Julia 1.12.6 on Ubuntu 24.04. We run the experiments on GitHub-hosted runners. CPU models vary across jobs, but we run all methods for a given path on the same CPU. We pin each run to a single CPU and warm up each method before timing it. Unless otherwise specified, we use lazy mode in the original affine chart with $256$-bit ball arithmetic and maximum depth $d_{\max}=8$.

The main benchmark covers $44$ distinct problems: $15$ random dense inputs, $4$ Katsura systems, $12$ Euclidean distance (ED) problems, $11$ Wilkinson polynomials and $2$ instances of the problem of finding lines on cubic surfaces \cite{brazelton2024monodromy}. In the ED problems, we track a critical point of the squared distance from a moving point to the surface $z^4=(x^2+y^2)^m$ using four seeds for each $m\in\{3,5,7\}$ (See \cite[Example 5]{duff2025galois} for $m=3$). For the Wilkinson polynomials, we track all $d$ roots of $f_t(x)=\prod_{j=1}^d(x-j)+\frac{it}{2^{23}}x^{d-1}$ for $20\leq d\leq30$. We use an imaginary perturbation to avoid the root collisions that occur with the real perturbation $-\frac{t}{2^{23}}$ (see \cite[pp. 42-43]{Wilkinson1963}). In the separate trace coarsening and preconditioning experiments, we also use Newton homotopies \cite{HauensteinLiddell2016}, which we label \textit{Newton} in the tables.

\subsection{Certification relative to numerical tracking}\label{sec:relative_experiments}

We compare the number of numerical steps $N$ with the number of accepted tubes $B$ and the number of certification attempts $T$, including rejections. We also compare the time required to generate a numerical trace with the time required to certify it. Results are recorded in \Cref{tab:trace_cost}.

\begin{table}[htbp]
\centering
\caption{Numerical tracking and a posteriori certification in lazy mode. The upper rows show individual paths from the experiment in \Cref{sec:coarsening_experiments}. The lower rows give sums over the main benchmark. Total time includes HC tracking and certification.}\label{tab:trace_cost}
\small
\setlength{\tabcolsep}{4pt}
\begin{tabular}{@{}lrrrrrrr@{}}
\hline
\multicolumn{2}{@{}l}{Individual path} & \multicolumn{2}{c}{$N$} & \multicolumn{2}{c}{$B$} & \multicolumn{2}{c}{$T$} \\
\hline
\multicolumn{2}{@{}l}{Dense (Newton, $n=4,d=3$)} & \multicolumn{2}{c}{$19$} & \multicolumn{2}{c}{$5$} & \multicolumn{2}{c}{$6$} \\
\multicolumn{2}{@{}l}{Katsura $6$} & \multicolumn{2}{c}{$51$} & \multicolumn{2}{c}{$31$} & \multicolumn{2}{c}{$53$} \\
\multicolumn{2}{@{}l}{ED ($m=7$)} & \multicolumn{2}{c}{$38$} & \multicolumn{2}{c}{$78$} & \multicolumn{2}{c}{$142$} \\
\hline
& & & & & \multicolumn{3}{c}{Time (seconds)} \\
\cline{6-8}
Problem & Paths & $N$ & $B$ & $T$ & Tracing (HC) & Certification & Total \\
\hline
Univariate & $525$ & $9172$ & $3935$ & $6045$ & $15.67$ & $239.92$ & $255.59$ \\
Dense multivariate & $2329$ & $87887$ & $28404$ & $49567$ & $303.60$ & $1147.03$ & $1450.62$ \\
Katsura & $464$ & $33319$ & $10125$ & $18838$ & $7.27$ & $247.46$ & $254.73$ \\
ED & $12$ & $386$ & $280$ & $501$ & $0.07$ & $17.89$ & $17.96$ \\
Cubic surfaces & $2$ & $21$ & $8$ & $8$ & $0.04$ & $0.12$ & $0.16$ \\
\hline
Total & $3332$ & $130785$ & $42752$ & $74959$ & $326.63$ & $1652.42$ & $1979.06$ \\
\hline
\end{tabular}
\end{table}

Coarsening substantially reduces the number of tubes relative to the number of numerical steps. Even counting rejected attempts, we find $T\leq N$ on most paths.

The balance between coarsening and bisection varies from path to path. On the ED path ($m=7$) in \Cref{tab:trace_cost}, we need more tubes than numerical steps. This path requires the most attempts per numerical step in the benchmark, yet $T\leq 2B$.

\begin{figure}[htbp]
\centering
\begin{tikzpicture}[x=0.085\linewidth,y=1.07cm,font=\footnotesize]
\definecolor{countdot}{RGB}{0,0,255}
\definecolor{countbound}{RGB}{255,0,0}
\def\countaxes#1#2{%
    \foreach \level in {1,1.5,2.5,3,3.5,4}{
    \draw[black!16,thin] (-0.11,\level) -- (4.82,\level);
    \node[left] at (-0.11,\level) {$\level$};
}
\draw[black!80,dashed,semithick] (-0.11,2) -- (4.82,2);
\node[left] at (-0.11,2) {$2$};
    \draw[black!70] (-0.11,4.08) -- (-0.11,0.85) -- (4.82,0.85);
    \foreach \tubes in {1,2,5,10,20,50,110}{
        \draw ({ln(\tubes)},0.85) -- ++(0,-0.06) node[below] {$\tubes$};
    }
    \node[font=\small] at (2.35,0.22) {Accepted tubes $B$};
    \node[font=\small] at (2.35,4.38) {#1};
    \draw[countbound,dashed,thick] plot[domain=0:4.70048,samples=65] (\x,{4-#2*exp(-\x)});
    \node[countbound,fill=white,inner sep=1pt] at (2.42,3.14) {$\displaystyle 4-\frac{#2}{B}$};
}
\def\countrow#1#2{%
    \pgfmathsetmacro{\countx}{ln(#1)}
    \fill[countdot] \foreach \valuecount in {#2} {(\countx,{\valuecount/#1}) circle[radius=0.84pt]};
}
\countaxes{Attempts per tube $\frac{T}{B}$}{3}
\countrow{1}{1}
\countrow{2}{2}
\countrow{3}{3}
\countrow{4}{4,5}
\countrow{5}{5,6,7,8}
\countrow{6}{7,8,9,10}
\countrow{7}{9,10,11,12,13}
\countrow{8}{11,12,13,14,15}
\countrow{9}{13,14,15,16,17}
\countrow{10}{15,16,17,18,19}
\countrow{11}{17,18,19,20,21,22}
\countrow{12}{19,20,21,22,23,24}
\countrow{13}{21,22,23,24,25,26}
\countrow{14}{23,24,25,26,27,28,29}
\countrow{15}{25,26,27,28,29,30}
\countrow{16}{27,28,29,30,31,32,34}
\countrow{17}{29,30,31,32,33,34}
\countrow{18}{30,31,32,33,34,35,36,37}
\countrow{19}{33,34,35,36,37,38,39}
\countrow{20}{34,35,36,37,38,39,40}
\countrow{21}{36,37,38,39,40,41,42,43}
\countrow{22}{37,38,39,40,41,42,43,44,47}
\countrow{23}{40,41,42,43,44,45,46,47,49}
\countrow{24}{43,44,45,46,47,48}
\countrow{25}{43,45,46,47,48,49,50}
\countrow{26}{44,45,46,47,48,49,50,51,52}
\countrow{27}{43,47,48,49,50,51,52,53,54,55}
\countrow{28}{47,48,50,51,52,54,55,56}
\countrow{29}{50,53,54,55,56,57,58,59}
\countrow{30}{53,55,56,57,58,59,60}
\countrow{31}{50,52,53,55,56,57,58,59,60,61,62,63,64}
\countrow{32}{54,56,57,58,59,60,61,62,63,64,65}
\countrow{33}{57,58,59,60,62,63,64,65,67}
\countrow{34}{57,61,63,66,67}
\countrow{35}{61,62,64,65,66,67,69}
\countrow{36}{61,66,67,69,70,71}
\countrow{37}{65,66,77}
\countrow{38}{63}
\countrow{39}{64,66,67,68,69,70,73,74,75,77}
\countrow{40}{70,72,73,77}
\countrow{41}{71,72,76,78,80,81}
\countrow{42}{74,76,81}
\countrow{43}{74}
\countrow{44}{74,82}
\countrow{45}{78,82,84}
\countrow{46}{77,80}
\countrow{47}{86}
\countrow{48}{91,94}
\countrow{49}{85,86}
\countrow{50}{87,88,89}
\countrow{51}{89,90}
\countrow{52}{91}
\countrow{54}{93,96,101}
\countrow{56}{99}
\countrow{58}{103}
\countrow{60}{105}
\countrow{70}{128}
\countrow{75}{132}
\countrow{78}{142}
\countrow{88}{160}
\countrow{100}{177}
\countrow{110}{199}
\begin{scope}[shift={(5.94,0)}]
\countaxes{Node certifications per tube $\frac{C}{B}$}{2}
\countrow{1}{2}
\countrow{2}{3}
\countrow{3}{4}
\countrow{4}{5,6}
\countrow{5}{6,7,8,9}
\countrow{6}{7,8,9,10,11}
\countrow{7}{8,9,10,11,12,13}
\countrow{8}{9,10,11,12,13,14,15,16}
\countrow{9}{11,12,13,14,15,16,17}
\countrow{10}{12,13,14,15,16,17,18}
\countrow{11}{12,13,14,15,16,17,18,19,20}
\countrow{12}{15,16,17,18,19,20,21,22}
\countrow{13}{14,15,16,17,18,19,20,21,22,23,24}
\countrow{14}{16,17,18,19,20,21,22,23,24,25}
\countrow{15}{16,17,18,19,20,21,22,23,24,25,26,27}
\countrow{16}{19,20,21,22,23,24,25,26,27,28,29}
\countrow{17}{19,21,22,23,24,25,26,27,28,29,30,31}
\countrow{18}{19,22,23,24,25,26,27,28,29,30,31,32,33}
\countrow{19}{20,21,23,24,25,26,27,28,29,30,31,32,33,34,35}
\countrow{20}{21,22,23,24,25,26,27,28,29,30,31,32,33,36,37}
\countrow{21}{22,23,25,26,27,28,29,30,31,32,33,35,38,39}
\countrow{22}{23,25,27,28,29,30,31,32,33,34,35,40,41}
\countrow{23}{26,28,29,30,31,32,33,34,35,36,37,42,43}
\countrow{24}{25,26,29,30,31,32,33,34,35,36,37,38,39,45}
\countrow{25}{28,30,31,32,33,34,35,36,37,38,39,40,41,42,46,47}
\countrow{26}{27,30,31,32,34,35,36,37,38,39,40,48,49}
\countrow{27}{29,30,31,32,33,34,35,36,37,38,39,40,41,42,43,50,51}
\countrow{28}{32,33,37,38,39,40,41,43}
\countrow{29}{33,37,38,39,40,42,44,45}
\countrow{30}{34,35,37,38,41,42,44,45,46,47,48}
\countrow{31}{33,35,36,37,38,39,40,41,42,43,44,45,46,47,48,49}
\countrow{32}{34,36,38,39,40,41,42,44,47,49}
\countrow{33}{37,38,40,41,42,43,46,48,50,53}
\countrow{34}{39,43,44,47,49,50}
\countrow{35}{38,41,42,46,47,52,55}
\countrow{36}{40,44,46,49,55}
\countrow{37}{45,48,53}
\countrow{38}{40}
\countrow{39}{42,44,45,47,48,50,53,54}
\countrow{40}{45,48,50,51,54}
\countrow{41}{46,47,49,50,51,52,53,56}
\countrow{42}{47,53,62}
\countrow{43}{46}
\countrow{44}{51,54}
\countrow{45}{52,57}
\countrow{46}{49,51}
\countrow{47}{55}
\countrow{48}{53,66}
\countrow{49}{53,58}
\countrow{50}{54,57,59}
\countrow{51}{54,57}
\countrow{52}{65}
\countrow{54}{58,63,68}
\countrow{56}{60}
\countrow{58}{64}
\countrow{60}{66}
\countrow{70}{74}
\countrow{75}{78}
\countrow{78}{81}
\countrow{88}{91}
\countrow{100}{105}
\countrow{110}{123}
\end{scope}
\end{tikzpicture}
\caption{Number of attempts and node certifications per accepted tube. For comparison, the dashed curves show the respective upper bounds $4-\frac{3}{B}$ and $4-\frac{2}{B}$ derived later in \Cref{cor:certification_attempts}. The horizontal axes are logarithmic.}\label{fig:work_per_tube}
\end{figure}
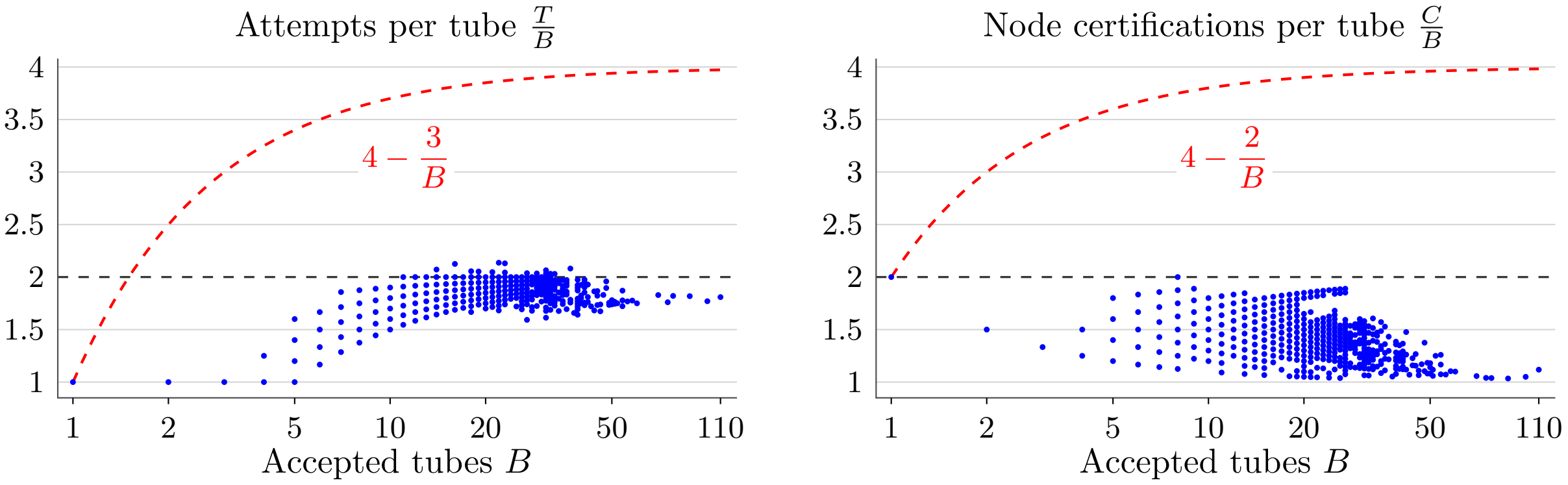

Let $C$ denote the number of distinct nodes at which we certify a root, including those introduced by subdivision. Across the benchmark, $T\leq2B$ on all but $20$ paths and $C\leq2B$ on every path (\Cref{fig:work_per_tube}). These observations suggest that both counts can be bounded in terms of the number of accepted tubes alone. We establish such bounds in \Cref{sec:coarsening_cost}.

Although certification typically takes fewer attempts than HC takes numerical steps, it accounts for most of the running time. In aggregate, certifying the traces takes about five times as long as generating them. 

\subsection{Effect of trace coarsening}\label{sec:coarsening_experiments}

We investigate the effect of trace coarsening. For each of $12$ paths, we fix the HC trace and vary only how we select the endpoints of each candidate interval. We compare $ B$, the number of accepted tubes; $ T$, the number of certification attempts; and the time required to certify the trace.

The first strategy tests every interval between consecutive trace nodes. The second starts with the entire interval $[0,1]$ and recursively splits each rejected interval at the interior trace node nearest its midpoint. Adaptive coarsening follows \Cref{alg:certify_trace} with $h_0=0.1$. All three strategies use the same bisection procedure if a test fails on consecutive nodes. We record the results in \Cref{tab:coarsening_experiments}.

\begin{table}[!htbp]
\centering
\caption{Endpoint selections on fixed traces. We report $ B$, $ T$, and certification time in milliseconds, excluding trace generation.}\label{tab:coarsening_experiments}
\small
\setlength{\tabcolsep}{3pt}
\begin{tabular}{@{}lrrrrrrrrrr@{}}
\hline
& & \multicolumn{3}{c}{Consecutive} & \multicolumn{3}{c}{Entire } & \multicolumn{3}{c}{Adaptive} \\
\cline{3-5}\cline{6-8}\cline{9-11}
Problem & $N$ & $B$ & $T$ & Time (ms) & $B$ & $T$ & Time (ms) & $B$ & $T$ & Time (ms) \\
\hline
Wilkinson ($d=20$) & $15$ & $15$ & $15$ & $63.5$ & $5$ & $9$ & $40.3$ & $5$ & $6$ & $29.5$ \\
\hline
Dense ($n=1,d=20$) & $14$ & $14$ & $14$ & $55.6$ & $5$ & $9$ & $40.5$ & $7$ & $10$ & $44.6$ \\
Dense ($n=2,d=5$) & $22$ & $22$ & $22$ & $47.2$ & $6$ & $11$ & $25.6$ & $7$ & $11$ & $27.9$ \\
Dense ($n=4,d=3$) & $36$ & $36$ & $36$ & $233.6$ & $11$ & $21$ & $158.8$ & $11$ & $19$ & $148.0$ \\
Dense ($n=5,d=3$) & $26$ & $26$ & $26$ & $321.1$ & $4$ & $7$ & $110.3$ & $5$ & $7$ & $105.1$ \\
Dense (Newton, $n=4,d=3$) & $19$ & $19$ & $19$ & $102.2$ & $6$ & $11$ & $68.4$ & $5$ & $6$ & $36.5$ \\
Dense (Newton, $n=6,d=3$) & $33$ & $33$ & $33$ & $687.9$ & $7$ & $13$ & $308.1$ & $7$ & $11$ & $275.9$ \\
\hline
Katsura $6$ & $51$ & $53$ & $55$ & $285.5$ & $29$ & $57$ & $395.5$ & $31$ & $53$ & $359.6$ \\
Katsura $7$ & $68$ & $68$ & $68$ & $471.2$ & $16$ & $31$ & $296.3$ & $15$ & $27$ & $272.9$ \\
\hline
Cubic surfaces & $10$ & $10$ & $10$ & $178.2$ & $3$ & $5$ & $113.4$ & $4$ & $4$ & $76.2$ \\
ED ($m=5$) & $39$ & $83$ & $127$ & $3257.3$ & $71$ & $141$ & $3385.6$ & $70$ & $128$ & $3201.7$ \\
ED ($m=7$) & $38$ & $89$ & $140$ & $10070.1$ & $78$ & $155$ & $10310.1$ & $78$ & $142$ & $9845.4$ \\
\hline
\end{tabular}
\end{table}

All three strategies certify every path and give identical endpoints. Both coarsening strategies use fewer tubes than testing consecutive nodes on every path. Adaptive coarsening incurs fewer rejections than testing the entire trace first, even on paths where it uses more tubes. It is the fastest strategy on most paths.

For Katsura 6, adaptive coarsening reduces both the number of tubes and the number of certification attempts, yet takes longer than testing consecutive nodes. This illustrates that the cost of individual certification attempts can vary substantially. On the two ED paths, adaptive coarsening reduces the number of tubes. However, the additional unsuccessful attempts to merge intervals nearly offset this reduction, leaving little improvement in certification time.

\subsection{Effect of trace density}\label{sec:trace_density}

To measure how trace density affects the cost of certification in lazy mode, we fix the endpoint selection strategy and vary only the maximum step size in HC. For each of two paths, we generate six traces with the same homotopy and starting root. \Cref{tab:trace_density} shows three settings per path.

\begin{table}[htbp]
\centering
\caption{Effect of trace density on certification in lazy mode. The ED path uses seed $4$. Times exclude trace generation. For ED, we report the median of four runs after warm-up.}\label{tab:trace_density}
\small
\renewcommand{\arraystretch}{1.35}
\begin{tabular}{@{}llrrrrr@{}}
\hline
Path & HC step limit & $N$ & $B$ & $T$ & $C$ & Time (ms) \\
\hline
Dense ($n=5,d=4$) & Default & $27$ & $8$ & $12$ & $13$ & $273.86$ \\
 & $\frac{1}{128}$ & $129$ & $7$ & $11$ & $11$ & $236.10$ \\
 & $\frac{1}{512}$ & $512$ & $8$ & $13$ & $13$ & $295.70$ \\
\hline
ED ($m=5$) & Default & $39$ & $70$ & $128$ & $74$ & $2953.27$ \\
 & $\frac{1}{128}$ & $129$ & $72$ & $132$ & $75$ & $3051.81$ \\
 & $\frac{1}{512}$ & $512$ & $79$ & $150$ & $86$ & $3160.73$ \\
\hline
\end{tabular}
\end{table}

For the dense system, $B$ and $C$ are similar, even with different intermediate step sizes. For the ED path, $B$ and $C$ increase modestly. On both paths, certification time grows much more slowly than $N$ between the default and densest traces.

\subsection{Effect of polynomial preconditioning}\label{sec:preconditioning_experiments}

To assess the effect of polynomial preconditioning, we conduct two experiments on the $12$ paths in \Cref{sec:coarsening_experiments}. In both experiments, we compare four strategies for constructing $A$. The first three use the fixed matrix $A_{\frac{1}{2}}$, the linear interpolant of $A_0$ and $A_1$, and the quadratic interpolant in \Cref{sec:preconditioning}, respectively. The fourth strategy first tests the quadratic interpolant and retries with the cubic interpolant $\tilde{A}$ if the test fails.

In the first experiment, we let each strategy choose its own partition and compare the resulting tube counts and certification times. We exclude the time HC takes to generate the traces. In the second, we examine how the choice of $A$ affects the acceptance of a given interval. We retest all $T=424$ candidate intervals considered by the fourth strategy in the first experiment, including those it rejected. We record how many intervals each strategy accepts in \Cref{tab:preconditioning}.

\begin{table}[!htbp]
\centering
\small
\caption{Tube counts and certification times for the partition chosen by each strategy. The last column reports how many of the $424$ common candidate intervals each strategy accepts. Dashes indicate incomplete runs.}\label{tab:preconditioning}
\setlength{\tabcolsep}{4.5pt}
\begin{tabular}{@{}lrrrrrrr@{}}
\hline
& \multicolumn{2}{c}{$10$ non-ED paths} & \multicolumn{2}{c}{ED tubes} & \multicolumn{2}{c}{All $12$ paths} & \multicolumn{1}{c}{Retest} \\
\cline{2-3}\cline{4-5}\cline{6-7}\cline{8-8}
Strategy & $B$ & Time (s) & $m=5$ & $m=7$ & $B$ & Time (s) & Accepted of $424$ \\
\hline
Fixed & $198$ & $1.403$ & \textemdash & \textemdash & \textemdash & \textemdash & $40$ \\
Linear & $119$ & $0.937$ & $206$ & $248$ & $573$ & $34.36$ & $75$ \\
Quadratic & $101$ & $0.943$ & $80$ & $85$ & $266$ & $13.65$ & $224$ \\
Cubic retry & $97$ & $1.087$ & $70$ & $78$ & $245$ & $13.69$ & $245$ \\
\hline
\end{tabular}
\end{table}

In the first experiment, the fixed matrix reaches $d_{\max}=8$ on both ED paths, so we compare all four strategies on the $10$ remaining paths. Across all $12$ paths, switching from linear to quadratic interpolation reduces $B$ from $573$ to $266$. Cubic retries reduce $B$ further with little change in total time, although they increase certification time on most paths. On every path certified with the fixed preconditioner, even linear interpolation reduces both the number of tubes and the certification time.

In the second experiment, each strategy accepts every interval accepted by the preceding strategy in \Cref{tab:preconditioning}. Taken together, these experiments show that polynomial preconditioning allows us to certify longer intervals and thus cover the same paths with fewer tubes.

\subsection{Comparison with certified path trackers}\label{sec:tracker_comparison}

We compare a posteriori certification with direct tracking in CHT and \texttt{algpath} \cite{guillemot2025certified}. The direct CHT tracker follows \cite{GuillemotLairez2024} and adapts the precision starting at $53$ bits. Since both CHT methods are implemented in Julia, we use the direct CHT tracker as our primary benchmark and include the Rust implementation \texttt{algpath} for reference. A posteriori times include HC trace generation. For \texttt{algpath}, we report internal tracking time in Arb mode. All methods complete all paths listed in \Cref{tab:tracker_comparison}.

\begin{table}[!htbp]
\centering
\caption{Accepted tubes ($B$), accepted steps and time in seconds, summed over all listed starts for each problem. Rows labeled \textit{sampled} use total degree homotopies with $100$ starting roots drawn at random with replacement. Boldface indicates the shortest time in each row.}\label{tab:tracker_comparison}
\footnotesize
\setlength{\tabcolsep}{2pt}
\begin{tabular}{@{}lrrrrrrrrrrr@{}}
\hline
& & \multicolumn{6}{c}{CHT} & \multicolumn{4}{c}{\texttt{algpath}} \\
\cline{3-8}\cline{9-12}
& & \multicolumn{2}{c}{A posteriori} & \multicolumn{2}{c}{Affine} & \multicolumn{2}{c}{Homogenized} & \multicolumn{2}{c}{Affine} & \multicolumn{2}{c}{Homogenized} \\
\cline{3-4}\cline{5-6}\cline{7-8}\cline{9-10}\cline{11-12}
Problem & Paths & $B$ & Time & Steps & Time & Steps & Time & Steps & Time & Steps & Time \\
\hline
Wilkinson ($d=20$) & $20$ & $79$ & $0.59$ & $384$ & $1.06$ & $384$ & $3.56$ & $374$ & $0.24$ & $320$ & $\mathbf{0.19}$ \\
Wilkinson ($d=21$) & $21$ & $101$ & $0.85$ & $505$ & $1.52$ & $505$ & $5.21$ & $485$ & $0.32$ & $414$ & $\mathbf{0.25}$ \\
Wilkinson ($d=22$) & $22$ & $125$ & $1.17$ & $646$ & $2.08$ & $646$ & $7.38$ & $612$ & $0.43$ & $515$ & $\mathbf{0.34}$ \\
Wilkinson ($d=23$) & $23$ & $154$ & $1.57$ & $807$ & $2.67$ & $807$ & $10.03$ & $756$ & $0.54$ & $625$ & $\mathbf{0.41}$ \\
Wilkinson ($d=24$) & $24$ & $183$ & $2.05$ & $995$ & $3.59$ & $995$ & $16.15$ & $929$ & $0.72$ & $755$ & $\mathbf{0.53}$ \\
Wilkinson ($d=25$) & $25$ & $211$ & $2.68$ & $1217$ & $4.72$ & $1217$ & $21.59$ & $1110$ & $0.85$ & $895$ & $\mathbf{0.66}$ \\
Wilkinson ($d=26$) & $26$ & $247$ & $3.51$ & $1464$ & $6.48$ & $1464$ & $29.56$ & $1327$ & $1.06$ & $1049$ & $\mathbf{0.78}$ \\
Wilkinson ($d=27$) & $27$ & $285$ & $4.38$ & $1755$ & $8.32$ & $1755$ & $38.17$ & $1573$ & $1.33$ & $1222$ & $\mathbf{0.98}$ \\
Wilkinson ($d=28$) & $28$ & $319$ & $5.40$ & $2087$ & $10.72$ & $2087$ & $47.62$ & $1846$ & $1.59$ & $1413$ & $\mathbf{1.13}$ \\
Wilkinson ($d=29$) & $29$ & $359$ & $6.56$ & $2469$ & $14.31$ & $2469$ & $63.15$ & $2147$ & $1.89$ & $1620$ & $\mathbf{1.35}$ \\
Wilkinson ($d=30$) & $30$ & $402$ & $8.03$ & $2868$ & $17.69$ & $2868$ & $79.13$ & $2503$ & $2.29$ & $1844$ & $\mathbf{1.61}$ \\
\hline
Dense ($n=1,d=10$) & $10$ & $39$ & $0.69$ & $145$ & $0.35$ & $145$ & $0.35$ & $131$ & $\mathbf{0.19}$ & $131$ & $0.20$ \\
Dense ($n=1,d=20$) & $20$ & $112$ & $3.90$ & $822$ & $4.57$ & $822$ & $4.48$ & $673$ & $1.82$ & $673$ & $\mathbf{1.81}$ \\
Dense ($n=1,d=30$) & $30$ & $149$ & $9.83$ & $1032$ & $9.69$ & $933$ & $10.11$ & $985$ & $4.26$ & $898$ & $\mathbf{3.85}$ \\
Dense ($n=1,d=40$) & $40$ & $224$ & $26.70$ & $1768$ & $24.58$ & $1720$ & $26.08$ & $1604$ & $9.06$ & $1561$ & $\mathbf{8.77}$ \\
Dense ($n=1,d=50$) & $50$ & $361$ & $74.12$ & $8461$ & $204.19$ & $3087$ & $61.37$ & $6063$ & $39.06$ & $2751$ & $\mathbf{18.66}$ \\
Dense ($n=1,d=100$) & $100$ & $585$ & $103.54$ & $8922$ & $107.33$ & $6489$ & $72.45$ & $8267$ & $24.19$ & $6116$ & $\mathbf{18.28}$ \\
\hline
Dense ($n=2,d=5$) & $25$ & $222$ & $1.15$ & $1958$ & $3.45$ & $1389$ & $2.57$ & $1776$ & $1.33$ & $1262$ & $\mathbf{0.98}$ \\
Dense ($n=2,d=10$) & $100$ & $754$ & $15.77$ & $7399$ & $71.89$ & $6653$ & $62.01$ & $6715$ & $17.33$ & $6049$ & $\mathbf{15.71}$ \\
Dense ($n=2,d=20$) & $400$ & $3452$ & $514.88$ & $51841$ & $3794.39$ & $40149$ & $2843.83$ & $48166$ & $481.44$ & $36964$ & $\mathbf{370.81}$ \\
\hline
Dense ($n=4,d=3$) & $81$ & $902$ & $10.61$ & $6366$ & $34.08$ & $5312$ & $22.55$ & $6181$ & $8.69$ & $5003$ & $\mathbf{6.99}$ \\
Dense ($n=4,d=4$) & $256$ & $2845$ & $63.54$ & $22625$ & $338.97$ & $18059$ & $222.46$ & $21731$ & $63.46$ & $17059$ & $\mathbf{48.37}$ \\
Dense ($n=5,d=3$) & $243$ & $3364$ & $97.67$ & $27503$ & $506.29$ & $21268$ & $292.09$ & $26767$ & $98.86$ & $20132$ & $\mathbf{72.82}$ \\
Dense ($n=5,d=4$) & $1024$ & $13977$ & $653.89$ & $138086$ & $6493.38$ & $96644$ & $3866.90$ & $132521$ & $806.14$ & $91324$ & $\mathbf{539.71}$ \\
\hline
Dense (sampled, $n=4,d=3$) & $100$ & $1259$ & $\mathbf{17.95}$ & $10861$ & $67.34$ & $7426$ & $38.47$ & $10530$ & $26.09$ & $7192$ & $18.24$ \\
Dense (sampled, $n=6,d=3$) & $100$ & $1629$ & $\mathbf{75.16}$ & $14687$ & $461.63$ & $11929$ & $312.32$ & $14387$ & $113.73$ & $11657$ & $93.25$ \\
\hline
Katsura $4$ & $16$ & $286$ & $1.69$ & $1849$ & $1.73$ & $1327$ & $1.21$ & $1825$ & $1.11$ & $1295$ & $\mathbf{0.83}$ \\
Katsura $6$ & $64$ & $1100$ & $14.82$ & $9382$ & $22.12$ & $5293$ & $9.91$ & $9244$ & $11.71$ & $5047$ & $\mathbf{6.67}$ \\
Katsura $7$ & $128$ & $2350$ & $45.70$ & $15078$ & $41.07$ & $12570$ & $31.13$ & $14802$ & $26.25$ & $12084$ & $\mathbf{21.90}$ \\
Katsura $8$ & $256$ & $6389$ & $192.52$ & $56107$ & $226.30$ & $40140$ & $130.85$ & $55523$ & $134.22$ & $39198$ & $\mathbf{98.40}$ \\
\hline
ED ($m=3$) & $4$ & $43$ & $\mathbf{0.49}$ & $26882$ & $20.33$ & $11126$ & $14.01$ & $27050$ & $9.79$ & $10244$ & $4.93$ \\
ED ($m=5$) & $4$ & $115$ & $\mathbf{5.03}$ & $70997$ & $61.83$ & $27541$ & $98.70$ & $71688$ & $29.51$ & $10185$ & $5.30$ \\
ED ($m=7$) & $4$ & $122$ & $\mathbf{12.44}$ & $146134$ & $136.07$ & $47540$ & $188.49$ & $150339$ & $71.17$ & $19472$ & $12.54$ \\
\hline
Cubic surfaces & $2$ & $8$ & $\mathbf{0.16}$ & $75$ & $0.44$ & $75$ & $0.45$ & $76$ & $0.22$ & $76$ & $0.22$ \\
\hline
\end{tabular}
\end{table}

In every row of \Cref{tab:tracker_comparison}, the number of tubes used for a posteriori certification is significantly lower than for direct tracking methods. However, reducing the number of tubes does not always shorten running times. In particular, \texttt{algpath} is faster on all univariate and Katsura problems despite taking more steps.

Including the time spent in HC, a posteriori certification is faster than both direct CHT runs in $25$ of the $34$ rows. It also has the shortest reported time among all five methods for both sampled dense systems, all three ED problems and the cubic surface problems. For ED with $m=7$, the times for a posteriori certification and homogenized \texttt{algpath} are close.

The current Julia implementation is thus competitive with \texttt{algpath} on benchmark problems. An optimized Rust implementation of a posteriori certification could extend this advantage to a wider range of problems. 

\subsection{Certificate size and verification time}\label{sec:verification_experiments}

We test whether the verifier can certify the same solution path from a stored certificate without access to the HC trace or a new search for tubes. We compare the cost of verification with that of generating the certificate. To assess how storing interior trace nodes affects certificate size and verification time, we compare lazy and eager certification on the same path instances. Lazy mode stores only the $B+1$ boundary nodes of each chain. Hence, a node certified during an unsuccessful merge is omitted unless it later becomes a tube boundary. Eager mode also stores the interior trace nodes, allowing the verifier to check that their roots lie on the certified path.

For each path, we provide the verifier in \Cref{sec:storage} with the original homotopy, the starting point, and the stored certificate. We time verification separately from generation (see \Cref{tab:certificate_size}). 

\begin{table}[htbp]
\centering
\caption{Total certificates per mode. Generation excludes HC and file writing. Loading includes reading and parsing the files with a warm file cache.}\label{tab:certificate_size}
\small
\setlength{\tabcolsep}{5pt}
\begin{tabular}{@{}lrrrrrr@{}}
\hline
& \multicolumn{2}{c}{Nodes} &  & \multicolumn{3}{c}{Time (s)} \\
\cline{2-3}\cline{5-7}
Mode & Certified & Stored & Size (MiB) & Generation & Loading & Verification \\
\hline
Lazy & $61270$ & $46084$ & $15.05$ & $1652.42$ & $9.25$ & $1019.84$ \\
Eager & $135095$ & $135095$ & $35.69$ & $1733.60$ & $9.41$ & $1349.46$ \\
\hline
\end{tabular}
\end{table}

The verifier successfully accepts all certificates without access to the original HC traces. In both modes, verification takes less time in total than certificate generation. The verifier reconstructs $p$ and $A$ for each accepted tube and checks the stored radii. Thus, it avoids both the radius search and the cost of testing rejected intervals.

Lazy certification substantially reduces $C$ but saves little time during generation. On every path, the two modes give identical counts of accepted tubes, certification attempts, bisections, and rejected merges. The savings are more pronounced in storage and verification. By retaining only the boundary nodes, lazy mode more than halves the total file size and reduces verification time on most paths. The additional nodes in eager mode allow the verifier to check that the roots at the interior trace nodes also lie on the certified path.

\section{Complexity analysis}\label{sec:complexity}

We take the numerical trace given and study the termination and complexity of \Cref{alg:certify_trace}. Recall from \Cref{sec:relative_experiments} that $N$ counts numerical steps, $B$ accepted tubes, $T$ certification attempts and $C$ distinct nodes at which we certify a root. Can we bound $T$ and, in lazy mode, $C$ in terms of $B$ alone? How large can $B$ be relative to $N$?

We count each call to \Cref{alg:certify_segment} in the serial algorithm as one attempt, regardless of its arithmetic cost. Recall that each call to \Cref{alg:find_radii} tests at most $L$ candidate radius vectors per target and that $d_{\max}$ is the maximum bisection depth. With these limits fixed, \Cref{alg:certify_trace} terminates provided that its subroutines terminate. Each unsuccessful merge decreases $j$ with $i$ fixed, and each advance increases $i$. The algorithm may still return failure. We first bound the number of attempts in a successful run. We then derive a sufficient condition for certifying a single interval and use it to establish conditions for successful termination and a bound on $B$ in terms of the numerical trace.

\subsection{The cost of trace coarsening}\label{sec:coarsening_cost}

Consider a successful run of \Cref{alg:certify_trace}. We count one \emph{advance} whenever the algorithm updates $i$ to $j$. An advance may cover several numerical steps with a single tube. For instance, the four tubes in \Cref{fig:trace_coarsening} cover two, three, three and one numerical steps, respectively. Thus, $N=9$ and $M=B=4$ where $M$ denotes the number of advances. Conversely, if we bisect $[\tau_i,\tau_{i+1}]$ once and certify each half with a single tube, we append two tubes but advance only once, from $\tau_i$ to $\tau_{i+1}$.

Let $D$ be the total number of bisections. Each advance starts with one interval, and each bisection increases the number of intervals to be certified by one. Hence, $B=M+D$. In particular, $D=0$ in \Cref{fig:trace_coarsening}.

An unsuccessful attempt either leads to a bisection or rejects a proposed merge of two or more numerical steps. Let $W$ count the latter attempts, namely those that fail on $[\tau_i,\tau_j]$ with $j>i+1$. Since each successful attempt contributes one tube, the total number $T$ of attempts satisfies
\begin{equation}\label{eq:certification_attempts}
    T=B+D+W=2B-M+W.
\end{equation}
We first bound $W$ in terms of $M$.

\begin{thm}\label{thm:coarsening_cost}
Assume that the comparisons used to select trace nodes are exact. If \Cref{alg:certify_trace} terminates successfully after $M$ advances, then $W\leq 3(M-1)$.
\end{thm}

The bound holds in both eager and lazy modes and places no restriction on the ratios of consecutive numerical step sizes. It depends only on the rule for selecting candidate intervals. 

Arbitrarily many merge attempts can fail before a single advance. Each failure shortens the candidate interval, and the next target length after an advance is at most twice the distance advanced. This limits how quickly the algorithm can return to longer intervals.

\begin{proof}
Fix the left endpoint $\tau_i$. The available lengths are the distances $\tau_j-\tau_i$ to trace nodes with $j>i$. Recall that subdivision does not add its midpoints to the original trace. Hence, exactly $N-i$ lengths are available at $\tau_i$. For each available length $\ell$, let $R_i(\ell)$ be the length that \Cref{alg:certify_trace} would select if the merge failed. Set $R_i(\ell)=0$ if $\ell$ is the smallest available length. The trace determines $R_i(\ell)$ before we test the interval.

Suppose $R_i(\ell)>0$. The retry rule selects the length closest to $\frac{\ell}{2}$ among the available lengths strictly smaller than $\ell$, breaking ties in favor of the shorter length. Indeed, if $\frac{\ell}{2}$ exceeds the largest of these lengths, the rule sets the target to that length. If a second retry is possible, its length $R_i(R_i(\ell))$ was also available at the first retry. Since the rule selected the longer of the two lengths, their midpoint cannot exceed $\frac{\ell}{2}$. Otherwise, $R_i(R_i(\ell))$ would have been closer to $\frac{\ell}{2}$ than $R_i(\ell)$. Thus, $\ell\geq R_i(\ell)+R_i(R_i(\ell))$. If no second retry is possible, the inequality still holds since the second summand is zero.

If we read the candidate lengths at $\tau_i$ in reverse order, each term from the third onward is at least the sum of the preceding two. This suggests measuring how long a sequence we can build by prepending a shorter candidate after each unsuccessful merge.

To bound $W$ in terms of $M$, we seek a quantity that increases by at least one with each unsuccessful merge and decreases by at most a constant with each advance. If this quantity returns to its minimum just before the last advance, the preceding advances must account for all the increases. Consider all strictly increasing sequences $\ell_1,\dots,\ell_k$ of available lengths starting at the current candidate $\ell_1=\ell$. We require $\ell_2\geq \ell+R_i(\ell)$ if $k\geq2$ and $\ell_{s+2}\geq \ell_{s+1}+\ell_s$ for $1\leq s\leq k-2$. Define the \emph{potential} $\Phi$ as the largest possible $k$. The sequence consisting of $\ell$ alone gives $\Phi\geq1$.

Each unsuccessful merge increases $\Phi$ by at least one. To see this, prepend $R_i(\ell)$ to a sequence attaining the maximum. The inequality just proved gives the required bound on the new second term $\ell$. If the original sequence has a second term, it satisfies $\ell_2\geq \ell+R_i(\ell)$ by definition.

We now show that each advance before the last decreases $\Phi$ by at most three. Suppose we advance from $\tau_i$ to $\tau_j$ by $\ell$ and let $\ell_1,\dots,\ell_k$ attain the maximum before the advance. Since $\Phi\geq1$ after the advance, it suffices to consider $k\geq5$. Since $\ell_2>\ell$, the recurrence gives $\ell_3>2\ell,\ell_4>3\ell$ and $\ell_5>5\ell$. After the advance, the distances to the same nodes decrease by $\ell$. In particular, the available lengths at $\tau_j$ include $\ell_4-\ell>2\ell$ and $\ell_5-\ell>4\ell$.

Let $\hat{\ell}$ be the first candidate length at $\tau_j$. By \Cref{alg:certify_trace}, the algorithm sets the target length to $2\ell$ if it accepts the interval without subdivision and to $\ell$ otherwise. The nearest available length $\hat{\ell}$ may exceed $2\ell$, but it cannot exceed $\ell_4-\ell$ since the latter is already beyond the target. If $R_j(\hat{\ell})>0$, the algorithm chose $\hat{\ell}$ over the shorter length $R_j(\hat{\ell})$. Their midpoint is at most $2\ell$, so $\hat{\ell}+R_j(\hat{\ell})\leq4\ell<\ell_5-\ell$. If $R_j(\hat{\ell})=0$, then $\hat{\ell}+R_j(\hat{\ell})=\hat{\ell}\leq \ell_4-\ell<\ell_5-\ell$.

Thus, $\ell_5-\ell\geq \hat{\ell}+R_j(\hat{\ell})$, as required for the first two terms. We retain $\ell_s-\ell$ for every $5\leq s\leq k$. If $k\geq6$, the next term satisfies $\ell_6-\ell\geq \ell_5-\ell+\ell_4\geq \ell_5-\ell+\hat{\ell}$. Subtracting $\ell$ from each subsequent term preserves the recurrence since it reduces the left side by $\ell$ and the right side by $2\ell$. The resulting sequence has $k-3$ terms.

Immediately before the last advance, the candidate ends at $\tau_N$. Its length is the largest available, so $\Phi=1$. By then all $W$ unsuccessful merges and exactly $M-1$ advances have occurred. Since the initial potential is at least one, summing the changes gives $1\geq1+W-3(M-1)$, as claimed.
\end{proof}

The following hypothetical example shows that the linear dependence of $W$ on $M$ in \Cref{thm:coarsening_cost} is unavoidable under our interval selection rule without further assumptions.

\begin{example}\label{ex:coarsening_cost}
Let $m$ be a positive integer, $\lambda=\frac{5}{3}$ and $h_0=\frac{1}{10}$. Take $\tau_0=0,\tau_j=h_0\lambda^{j-2m-1}$ for $1\leq j\leq 2m+1$ and $\tau_{2m+2}=1$. Reject precisely those merges starting at $0$.

The first candidate ends at $\tau_{2m+1}=h_0$. Each rejection moves the right endpoint back one node since $\frac{1}{\lambda}$ is closer to $\frac{1}{2}$ than $\frac{1}{\lambda^2}$ is. After the first advance to $\tau_1$, the target $3\tau_1$ is closest to $\tau_3$. From each subsequent odd-indexed node $\tau_j$ with $3\leq j<2m+1$, doubling the previous step again skips one node since $\frac{\lambda+\lambda^2}{2}<3-\frac{2}{\lambda^2}<\lambda^2$. One final advance takes us from $h_0$ to $1$.

Thus, $W=2m$ and $M=m+2$, so $\frac{W}{M}$ tends to $2$ as $m$ tends to infinity. All $2m$ unsuccessful merges precede the first advance.
\end{example}

We now use \Cref{thm:coarsening_cost} to bound $T$ and, in lazy mode, $C$ in terms of $B$.

\begin{cor}\label{cor:certification_attempts}
Suppose that \Cref{alg:certify_trace} terminates successfully under the assumptions of \Cref{thm:coarsening_cost}. Then, $T\leq 4B-2D-3\leq 4B-3$. In lazy mode, we also have $B+1\leq C\leq 4B-3D-2$.
\end{cor}

\begin{proof}
By \eqref{eq:certification_attempts} and \Cref{thm:coarsening_cost}, $T\leq B+D+3(M-1)=4B-2D-3$ since $M=B-D$.

In lazy mode, we certify roots at the $B+1$ distinct endpoints of the $B$ accepted tubes. These endpoints include every midpoint introduced by subdivision. Any other node at which we certify a root must have been the right endpoint of an unsuccessful merge. Since each such attempt introduces at most one additional node, $B+1\leq C\leq B+1+W$. By \Cref{thm:coarsening_cost} and $M=B-D$, we obtain $C\leq B+1+3(M-1)=4B-3D-2$.
\end{proof}

In eager mode, $C=N+1+D$ since we certify roots at all $N+1$ original nodes and at the $D$ midpoints. In lazy mode, we can bound both $T$ and $C$ in terms of $B$ alone, regardless of $N$.

\subsection{A local sufficient condition}\label{sec:local_condition}

We derive a sufficient condition on $h$ for the existence of $r>\boldsymbol{0}$ satisfying $q_{\mathrm{B}}(I,p,A,r)<1$ on $I=[a,a+h]$. Let $c^\star(t)$ be a regular solution path in a fixed affine chart for $t\in[0,1]$. We assume exact arithmetic and use the exact values and tangents of $c^\star(t)$ at the endpoints of $I$.

Constructing the cubic Hermite interpolant $p$ requires only the values and first derivatives of $c^\star(t)$ at the two endpoints. To analyze $p$ using data at a single point $t\in I$, we introduce the cubic Taylor polynomial $C_3(u)=\sum_{\ell=0}^3\frac{u^\ell}{\ell!}(c^\star)^{(\ell)}(t)$. Since cubic Hermite interpolation reproduces $C_3$ exactly, it suffices to estimate the contribution of the Taylor remainder $c^\star(t+u)-C_3(u)$ to $p$. To derive an equation for this remainder, we expand
\begin{equation}\label{eq:local_expansion}
Df_t(c^\star(t))^{-1}f_{t+u}(C_3(u)+w)-w=\sum_{j,\beta}a_{j,\beta}u^jw^\beta
\end{equation}
where $a_{j,\beta}=\begin{bmatrix}a_{1,j,\beta}&\cdots&a_{n,j,\beta}\end{bmatrix}^\top$. Substituting $w=c^\star(t+u)-C_3(u)$ into \eqref{eq:local_expansion} and using $f_{t+u}(c^\star(t+u))=\boldsymbol{0}$, we obtain $w=-\sum_{j,\beta}a_{j,\beta}u^jw^\beta$. This equation allows us to bound the Taylor remainder directly from the coefficients $a_{j,\beta}$.

To bound the terms of degree $j$ in $u$ and degree $k$ in $w$, set $\gamma_{j,k}=\max_{1\leq\ell\leq n}\sum_{|\beta|=k}|a_{\ell,j,\beta}|$. Since $f_{t+u}(c^\star(t+u))=\boldsymbol{0}$ and $C_3$ agrees with $c^\star(t+u)$ through degree three in $u$, we have $\gamma_{j,0}=0$ for $0\leq j\leq3$. Since $C_3(0)=c^\star(t)$, the linear term in $w$ at $u=0$ in \eqref{eq:local_expansion} is $(Df_t(c^\star(t))^{-1}Df_t(c^\star(t))-I_n)w=\boldsymbol{0}$. Thus, $\gamma_{0,1}=0$.

To see how the choice of radii constrains the interval length $h$, consider a common radius $R>0$ in all coordinates. For $|u|\leq h$, the terms of degree $j$ in $u$ and degree $k$ in $w$ in \eqref{eq:local_expansion} contribute at most $\gamma_{j,k}h^jR^{k-1}$ to each normalized row sum in \eqref{eq:certification_score}. For $k=1$, this bound is independent of $R$. Increasing $R$ reduces the bound for the residual but increases it for every nonzero term of degree $k\geq2$ in $w$. We can eliminate $R$ by combining the two bounds,
\[\left(\frac{\gamma_{i,0}h^i}{R}\right)^{k-1}\gamma_{j,k}h^jR^{k-1}=\gamma_{i,0}^{k-1}\gamma_{j,k}h^{i(k-1)+j}.\]
Taking the corresponding roots with respect to the powers of $h$ leads us to define
\begin{equation}\label{eq:local_mu}
\mu(t)=\max\left\{\max_{j\geq1}\gamma_{j,1}^{\frac{1}{j}},\max_{\substack{i\geq4,\ j\geq0\\k\geq2}}\left(\gamma_{i,0}^{k-1}\gamma_{j,k}\right)^{\frac{1}{i(k-1)+j}}\right\}.
\end{equation}
Although $\mu(t)$ is defined using $C_3$ and $Df_t(c^\star(t))^{-1}$, the following bound applies to the Hermite centerline $p$ and the quadratic preconditioner $A$.

\begin{thm}\label{thm:local_condition}
Let $I=[a,a+h]\subset[0,1]$ with $h>0$ and let $p$ be the cubic Hermite interpolant of $c^\star(a+hv)$ at $v=0,1$ as in \Cref{sec:centerline}. If $h\mu(t)\leq\frac{1}{10}$ for some $t\in I$, then $Df_{a+hv}(p(v))$ is nonsingular at $v=0,\frac{1}{2},1$. Let $A$ be the quadratic interpolant of the exact inverse Jacobians at these three points as in \Cref{sec:preconditioning}. Then, there exists a vector $r$ with $r_1=\dots=r_n>0$ such that $q_{\mathrm{B}}(I,p,A,r)<\frac{1}{2}$.
\end{thm}

The key observation is that \eqref{eq:local_mu} allows us to rescale $u$ and all coordinates of $w$ so that the rescaled $\gamma_{j,k}$ are at most one. We use these bounds to estimate $p(v)-C_3(a+hv-t)$ and then control $A$ by interpolating at $v=0,\frac{1}{2},1$. Finally, we bound $q_{\mathrm{B}}$ using the coefficients in powers of $2v-1$.

\begin{proof}
Fix $t\in I$ such that $h\mu(t)\leq\frac{1}{10}$.

\begin{claim}
We can choose a common scale $R>0$ such that $(10h)^jR^{k-1}\gamma_{j,k}\leq1$ for all $j,k$.
\end{claim}

This bound will allow us to apply Rouch\'e's theorem directly to the equation for the normalized Taylor remainder.

Set $u=10hz$, so $|z|\leq\frac{1}{10}$ whenever $t+u\in I$. For $R>0$, write $c^\star(t+10hz)=C_3(10hz)+Ry(z)$. Note that $y(z)$ is the scaled gap between $C_3(10hz)$ and $c^\star(t+10hz)$. Substituting $u=10hz$ and $w=Ry(z)$ into \eqref{eq:local_expansion} and dividing by $R$ gives
\begin{equation}\label{eq:yz}
    y(z)=-\sum_{j,\beta}(10h)^jR^{|\beta|-1}a_{j,\beta}z^jy(z)^\beta.
\end{equation}
For fixed $j,k$, we can factor $(10h)^jR^{k-1}$ out of each row sum since $|\beta|=k$ throughout the sum. Thus, by the definition of $\gamma_{j,k}$,
\[\max_{1\leq\ell\leq n}\sum_{|\beta|=k}\left|(10h)^jR^{|\beta|-1}a_{\ell,j,\beta}\right|=(10h)^jR^{k-1}\max_{1\leq\ell\leq n}\sum_{|\beta|=k}|a_{\ell,j,\beta}|=(10h)^jR^{k-1}\gamma_{j,k}.\]

For $k=1$, this bound is independent of $R$. We have $\gamma_{0,1}=0$, and for $j\geq1$ the first maximum in \eqref{eq:local_mu} gives $(10h)^j\gamma_{j,1}\leq(10h\mu(t))^j\leq1$.

For $k=0$, we require $\frac{(10h)^i\gamma_{i,0}}{R}\leq1$, which gives a lower bound on $R$ for each $i\geq4$ since $\gamma_{i,0}=0$ for $i<4$. For $k\geq2$, the inequality $(10h)^jR^{k-1}\gamma_{j,k}\leq1$ gives an upper bound on $R$ whenever $\gamma_{j,k}>0$. Thus, we need
\[(10h)^i\gamma_{i,0}\leq R\leq\left(\frac{1}{(10h)^j\gamma_{j,k}}\right)^{\frac{1}{k-1}}\]
for all $i\geq4,j\geq0$ and $k\geq2$ with $\gamma_{j,k}>0$. The second maximum in \eqref{eq:local_mu} gives
\[\left((10h)^i\gamma_{i,0}\right)^{k-1}(10h)^j\gamma_{j,k}\leq(10h\mu(t))^{i(k-1)+j}\leq1.\]
Hence, every lower bound on $R$ is at most every upper bound. Since there are only finitely many nonzero coefficients and all upper bounds are positive, such an $R$ exists.

\begin{claim}
The scaled Taylor remainder satisfies $\|y(z)\|_\infty<0.001$ and $\|y'(z)\|_\infty\leq0.02$ for $|z|\leq0.1$.
\end{claim}

For this choice of $R$, write
\begin{equation}\label{eq:scaled_system}
\frac{1}{R}Df_t(c^\star(t))^{-1}f_{t+10hz}(C_3(10hz)+Rw)=w+E(z,w)
\end{equation}
where $E(z,w)=\sum_{j,\beta}(10h)^jR^{|\beta|-1}a_{j,\beta}z^jw^\beta$ by \eqref{eq:local_expansion}. Thus, \eqref{eq:yz} reads $y(z)=-E(z,y(z))$. For $|z|\leq\alpha<1$ and $\|w\|_\infty\leq\eta<1$, each group of terms of degrees $j,k$ contributes at most $\alpha^j\eta^k$ to the absolute sum in each row. Since $\gamma_{j,0}=0$ for $j<4$ and $\gamma_{0,1}=0$, summing the geometric series gives
\[\|E(z,w)\|_\infty\leq\sum_{j\geq4}\alpha^j+\sum_{j,k\geq1}\alpha^j\eta^k+\sum_{k\geq2}\eta^k=\frac{\alpha^4}{1-\alpha}+\frac{\alpha\eta}{(1-\alpha)(1-\eta)}+\frac{\eta^2}{1-\eta}=:\mathcal{E}(\alpha,\eta).\]

We take a larger disk in $z$ to bound both $y$ and $y'$ on $|z|\leq0.1$. Since $\mathcal{E}(0.15,0.001)<0.001$, the Rouch\'e theorem gives exactly one simple root of $w+E(z,w)$ in $\|w\|_\infty<0.001$ for each $|z|\leq0.15$. By the implicit function theorem and uniqueness, this root is an analytic function of $z$. It agrees with $y(z)$ whenever $t+10hz\in I$ since $y(0)=\boldsymbol{0}$ and the continuous path $y$ cannot meet the boundary $\|w\|_\infty=0.001$. Thus, $y$ extends analytically to this disk. For $|z|\leq0.1$, Cauchy's estimate on the circle of radius $0.05$ centered at $z$ gives $\|y'(z)\|_\infty\leq\frac{0.001}{0.05}=0.02$.

\begin{claim}
In powers of $2v-1$, the difference $p(v)-C_3(a+hv-t)$ has coefficient norm at most $0.005R$.
\end{claim}

We now return to the parameter $v\in[0,1]$ and write $z(v)=\frac{a+hv-t}{10h}$. Equation \eqref{eq:hermite_centerline} expresses $p(v)$ as a linear combination of the two endpoint values and their derivatives. Hence, we may interpolate the two terms in $c^\star(a+hv)=C_3(a+hv-t)+Ry(z(v))$ separately. Since $C_3(a+hv-t)$ has degree at most three in $v$, Hermite interpolation reproduces it exactly. Thus, $p(v)=C_3(a+hv-t)+RP(v)$ where $P$ is the cubic Hermite interpolant of $y(z(v))$.

We expand in powers of $2v-1$ since it takes the values $-1,0,1$ at the three interpolation nodes for $A$. For $g(v)=\sum_j g_j(2v-1)^j$, let $\|g\|_{\mathrm{coef}}=\sum_j|g_j|$. For a vector or matrix of polynomials, we take the maximum over the rows of the sum of the entry norms in each row. These norms are submultiplicative by the triangle inequality. Since $z(v)=\frac{a+\frac{h}{2}-t}{10h}+\frac{2v-1}{20}$ and $t\in I$, we have $\|z\|_{\mathrm{coef}}\leq0.1$.

At $v=0,1$, we have $\|y(z(v))\|_\infty<0.001$ and $\|y'(z(v))z'(v)\|_\infty\leq0.002$. Expanding the basis polynomials in \eqref{eq:hermite_centerline} in powers of $2v-1$, we find that the two basis polynomials multiplying the endpoint values each have norm $\frac{3}{2}$ and those multiplying the derivatives with respect to $v$ each have norm $\frac{1}{2}$. Hence, $\|P\|_{\mathrm{coef}}\leq3\cdot0.001+0.002=0.005$.

\begin{claim}
The quadratic preconditioner $A$ is well defined and satisfies $\|ADf_t(c^\star(t))-I_n\|_{\mathrm{coef}}\leq\frac{1}{7}$.
\end{claim}

For $|\beta|=k\geq1$, differentiating $w^\beta$ with respect to $w_i$ gives a factor of $\beta_i$ and leaves $k-1$ factors whenever $\beta_i>0$. Hence, at $w=P(v)$, the sum of the coefficient norms of these derivatives is at most $\sum_i\beta_i\|P\|_{\mathrm{coef}}^{k-1}=k\|P\|_{\mathrm{coef}}^{k-1}$. Differentiating \eqref{eq:scaled_system} with respect to $w$ at $z=z(v)$ and $w=P(v)$ and applying the same row bounds as in the definition of $\mathcal{E}$ with $\|z\|_{\mathrm{coef}}\leq0.1$ and $\|P\|_{\mathrm{coef}}\leq0.005$, we obtain
\begin{align*}
\|Df_t(c^\star(t))^{-1}Df_{a+hv}(p(v))-I_n\|_{\mathrm{coef}}
&=\|D_wE(z(v),P(v))\|_{\mathrm{coef}}\\
&\leq\sum_{j,k\geq1}k(0.1)^j(0.005)^{k-1}+\sum_{k\geq2}k(0.005)^{k-1}\\
&=\frac{\partial\mathcal{E}}{\partial\eta}(0.1,0.005)=\frac{1}{0.9(1-0.005)^2}-1<\frac{1}{8}.
\end{align*}
Since $|2v-1|\leq1$ for $v\in[0,1]$, the coefficient norm bounds the induced infinity norm at each $v$. In particular, $Df_{a+hv}(p(v))$ is nonsingular at all three interpolation nodes.

At the interpolation nodes $v=0,\frac{1}{2},1$, the polynomial $2v-1$ takes the values $-1,0,1$, respectively. Thus, for $j\geq1$, the quadratic interpolant of $(2v-1)^j$ is $2v-1$ if $j$ is odd and $(2v-1)^2$ if $j$ is even. Since constants are reproduced exactly, linearity and the triangle inequality imply that quadratic interpolation at these nodes does not increase $\|\cdot\|_{\mathrm{coef}}$.

At each of the three nodes, $A(v)Df_{a+hv}(p(v))=I_n$, so
\[ADf_t(c^\star(t))-I_n=-ADf_t(c^\star(t))\left(Df_t(c^\star(t))^{-1}Df_{a+hv}(p(v))-I_n\right).\]
Since the left-hand side has degree at most two in $v$, it is precisely the quadratic interpolant of the right-hand side. Applying the preceding norm bound and submultiplicativity gives
\[\|ADf_t(c^\star(t))-I_n\|_{\mathrm{coef}}\leq\frac{1}{8}\|ADf_t(c^\star(t))\|_{\mathrm{coef}}\leq\frac{1}{8}(1+\|ADf_t(c^\star(t))-I_n\|_{\mathrm{coef}}).\]
Thus, $\|ADf_t(c^\star(t))-I_n\|_{\mathrm{coef}}\leq\frac{1}{7}$ and $\|ADf_t(c^\star(t))\|_{\mathrm{coef}}\leq\frac{8}{7}$.

\begin{claim}
Choosing $r_i=\frac{R}{10}$ for all $i$ gives $q_{\mathrm{B}}(I,p,A,r)<\frac{1}{2}$.
\end{claim}

To bound $q_{\mathrm{B}}(I,p,A,r)$ as defined in \Cref{sec:bernstein}, we show that $\|g\|_{\mathrm{coef}}$ bounds each coefficient of $g$ in the Bernstein basis on $[0,1]$. For $g(v)=\sum_{j=0}^m g_j(2v-1)^j$, we express each power in the Bernstein basis of degree $m$ by writing $(2v-1)^j=\left(v-(1-v)\right)^j\left(v+(1-v)\right)^{m-j}$. Expanding both factors, we collect the terms in $v^i(1-v)^{m-i}$ and divide by $\binom{m}{i}$ to obtain the $i$th Bernstein coefficient of $(2v-1)^j$. Then, we have
\[\frac{1}{\binom{m}{i}}\left|\sum_k(-1)^{j-k}\binom{j}{k}\binom{m-j}{i-k}\right|\leq\frac{1}{\binom{m}{i}}\sum_k\binom{j}{k}\binom{m-j}{i-k}=1\]
where both sums run over $0\leq k\leq j$ with $0\leq i-k\leq m-j$. By linearity, each Bernstein coefficient of $g$ has modulus at most $\sum_{j=0}^m|g_j|=\|g\|_{\mathrm{coef}}$.

By \eqref{eq:scaled_system},
\[\frac{1}{R}A(v)f_{a+hv}(p(v)+Rw)-w=(ADf_t(c^\star(t))-I_n)w+ADf_t(c^\star(t))\left(P(v)+E(z(v),P(v)+w)\right).\]
For this scaled expansion, the radii are all $0.1$. To bound each normalized row sum, we take the norm $\|\cdot\|_{\mathrm{coef}}$ of each coefficient of $w^\beta$, multiply by $0.1^{|\beta|}$, sum over $\beta$ and divide by $0.1$. Before division, each component of $P(v)+w$ contributes at most $0.005+0.1=0.105$. By submultiplicativity, the corresponding row sums for $E$ are at most $\mathcal{E}(0.1,0.105)<0.026$. Consequently,
\begin{align*}
q_{\mathrm{B}}(I,p,A,r)&\leq\|ADf_t(c^\star(t))-I_n\|_{\mathrm{coef}}+\|ADf_t(c^\star(t))\|_{\mathrm{coef}}\frac{\|P\|_{\mathrm{coef}}+\mathcal{E}(0.1,0.105)}{0.1}\\
&<\frac{1}{7}+\frac{8}{7}\frac{0.005+0.026}{0.1}<\frac{1}{2}.\qedhere
\end{align*}
\end{proof}

The bound $q_{\mathrm{B}}<\frac{1}{2}$ leaves a margin of at least $\frac{1}{2}$ in the Bernstein test. This margin can accommodate sufficiently small errors in the endpoint data, the computation of $A$, and the evaluation of the Bernstein coefficients.

\subsection{Complexity relative to the numerical trace}\label{sec:relative_complexity}

We combine \Cref{cor:certification_attempts} and \Cref{thm:local_condition} to bound the number $D$ of bisections in terms of the numerical trace and hence $B,T$ and $C$. We retain the assumptions of \Cref{sec:local_condition}. Recall that $G_i(r)=\sum_\beta\left(\max_k|b_{i,\beta,k}|\right)r^\beta$ and $q_{\mathrm{B}}(I,p,A,r)=\max_{1\leq i\leq n}\frac{G_i(r)}{r_i}$.

\begin{thm}\label{thm:relative_complexity}
Suppose that every requested node certification, including those at midpoints, succeeds on the path $c^\star(t)$. Let $\frac{1}{2}\leq\rho<1$. Consider each numerical step and each subinterval obtained by repeated bisection of a numerical step. Whenever such an interval satisfies the hypothesis of \Cref{thm:local_condition}, assume that $\boldsymbol{0}<r^{(0)}\leq r$ for a radius vector $r$ given by that theorem. Assume that $L$ is finite and large enough for \Cref{alg:find_radii} to succeed on the full $G$ for the quadratic preconditioner on every such interval satisfying the hypothesis.

Then, \Cref{alg:certify_trace} with no depth limit on bisection terminates successfully with
\[D\leq\sum_i\left(20\int_{\tau_i}^{\tau_{i+1}}\mu(t)\,dt-1\right)\]
where the sum runs over the numerical steps for which $\int_{\tau_i}^{\tau_{i+1}}\mu(t)\,dt>\frac{1}{10}$. Moreover, $B\leq N+D$ and $T\leq4N+2D-3$. In lazy mode, $C\leq4N+D-2$. In eager mode, $C=N+1+D$.
\end{thm}

\begin{proof}
On any such interval satisfying the hypothesis of \Cref{thm:local_condition}, we have $G(r)<\frac{1}{2}r\leq\rho r$. By \Cref{lem:radius_search}, the full test succeeds after finitely many iterations. Since all omitted terms are nonnegative, $G_S(r)\leq G(r)<r$ for every $S$. Thus, the partial sum cannot establish that no admissible radii exist. If no earlier verification succeeds, \Cref{alg:certify_segment} eventually computes all columns and succeeds with $G$.

By regularity of $c^\star(t)$ and \eqref{eq:local_mu}, $\mu$ is continuous and bounded on $[0,1]$. Hence, every sufficiently short subinterval satisfies the hypothesis of \Cref{thm:local_condition}. Each bisection halves the interval length, so the recursion terminates. For fixed $i$, each rejected merge decreases $j$ until a merge succeeds or $j=i+1$. In the latter case, the algorithm certifies $[\tau_i,\tau_{i+1}]$ directly or by bisection. Each advance therefore increases $i$ by at least one, and the algorithm reaches $i=N$ after at most $N$ advances.

Consider a numerical step $[\tau_i,\tau_{i+1}]$ that required bisection. Since the test failed on this step, \Cref{thm:local_condition} and the preceding argument imply $(\tau_{i+1}-\tau_i)\mu(t)>\frac{1}{10}$ throughout the step. Hence, $\int_{\tau_i}^{\tau_{i+1}}\mu(t)\,dt>\frac{1}{10}$.

The successive bisections form a binary tree rooted at $[\tau_i,\tau_{i+1}]$. Each failed interval has its two halves as children. The leaves are the intervals certified by a single tube. Each leaf $I$ has a parent of length $2|I|$ on which the test failed. By the same argument, $2|I|\mu(t)>\frac{1}{10}$ for every $t\in I$, so $\int_I\mu(t)\,dt>\frac{1}{20}$. Summing over the leaves bounds their number by $20\int_{\tau_i}^{\tau_{i+1}}\mu(t)\,dt$. The number of bisections is one less than the number of leaves. Summing over the steps that required bisection gives the bound on $D$.

Finally, $B=M+D\leq N+D$ since each advance covers at least one numerical step. Substituting this bound into \Cref{cor:certification_attempts} gives $T\leq4N+2D-3$ and, in lazy mode, $C\leq4N+D-2$. In eager mode, we certify roots at all $N+1$ original nodes and all $D$ midpoints.
\end{proof}

In particular, if $\int_{\tau_i}^{\tau_{i+1}}\mu(t)\,dt\leq\frac{1}{10}$ for every numerical step, then $D=0$ and $B\leq N$. More generally, if the sum in \Cref{thm:relative_complexity} is bounded by a constant multiple of $N$, then so are $B,T$ and $C$.

\section{Conclusion and outlook}\label{sec:outlook}

We developed an a posteriori method for certifying solution paths and implemented it in \texttt{CertifiedHomotopyTracking.jl}. Separating numerical tracking from certification lets us choose a partition adapted to the path we want to certify. A multivariate Rouch\'e test and checks at shared endpoints establish that the resulting chain of tubes contains a unique regular solution path. In particular, polynomial preconditioning helps us certify long, thin tubes, and trace coarsening lets each tube span several numerical steps. Our analysis shows that the total number of attempts, including failed merges, grows at most linearly with the final tube count.

We expect to extend CHT to certify an isolated singular endpoint by combining the cluster isolation method of \cite{BurrLeeLeykin2023} with the spiral endgame of \cite{CobianHauensteinWampler2026}.

CHT is designed to serve as an independent certifier in computer-assisted proofs. CHT converts numerical approximations into a chain of tube certificates. Given the homotopy and the starting point, a separate verifier can check this chain without rerunning the tracker or repeating the search for tubes.

As a first step toward formal verification, we use Lean 4.29.0 to check a chain of two tubes generated by CHT for the homotopy
\[f_t(x,y)=\begin{bmatrix}
x^2-1+\frac{i}{2}(y-1)-\frac{t}{16}\\
y^2-1+\frac{x-1}{2}-\frac{it}{16}
\end{bmatrix}.\]
CHT returns two tubes over $\left[0,\frac{1}{2}\right]$ and $\left[\frac{1}{2},1\right]$ with radius $2.0002\times10^{-8}$ in each coordinate.\footnote{The Lean code and the certificate are available at \url{https://github.com/klee669/CertifiedHomotopyTracking.jl/tree/paper-experiments-v1/paper/lean}.} As in \Cref{sec:storage}, we reconstruct the Hermite centerlines $p$ and polynomial preconditioners $A$ from $f_t$ and the stored data. Using only Lean and Mathlib, we check the coefficient inequalities and endpoint inclusions by exact integer arithmetic with \texttt{decide +kernel}. A fixed-point argument based on these bounds avoids the need to formalize the multivariate Rouch\'e theorem. 

We prove that exactly one continuous solution path starts at $\begin{bmatrix}1&1\end{bmatrix}^\top$ and stays in the prescribed tubes over $[0,1]$. Here, \texttt{Time} denotes $[0,1]$, \texttt{V} denotes $\mathbb{C}^2$ and \texttt{H t.val} represents $f_t$.
\begin{verbatim}
theorem unique_path :
  ∃! z : Time → V, Continuous z ∧ z zero = pair 1 1 ∧
    ∀ t, H t.val (z t) = 0 ∧ inTube t (z t)
\end{verbatim}
This proof is specific to one homotopy. Our long-term goal is a general Lean verifier that checks a path from the homotopy, the starting root, and a chain of tube certificates.

\section*{Acknowledgments}

We thank Rob Corless, Timothy Duff, and Jonathan D. Hauenstein for helpful discussions.

\bibliographystyle{abbrv}
\bibliography{ref}

\end{document}